\documentclass{article}
\usepackage{hyperref}
\usepackage{graphicx} 
\usepackage[utf8]{inputenc}
\usepackage[english]{babel}
\usepackage{amssymb,amsmath,amsfonts,amsthm}
\usepackage{thmtools}
\usepackage{centernot}
\usepackage{todonotes}
\usepackage{complexity}
\usepackage{fullpage}
\usepackage{tikz-cd}
\usepackage{tikz,xcolor,verbatim}
\usepackage[capitalise]{cleveref}
\usepackage{subcaption}
\usepackage{comment}
\usepackage{authblk}

\newcommand{\Aut}{\text{Aut}}

\newcommand{\lcm}{\ensuremath{\operatorname{lcm}}}
\newcommand{\nto}{\ensuremath{\centernot\longrightarrow}}

\theoremstyle{definition}
\newtheorem{theorem}  {Theorem}  [section]
\newtheorem{lemma}  [theorem]   {Lemma}
\newtheorem{corollary}[theorem] {Corollary}

\newtheorem{proposition} [theorem] {Proposition}
\newtheorem{claim} [theorem] {Claim}

\newcommand{\claimproof}{\renewcommand{\qedsymbol}{$\diamond$}}

\usetikzlibrary{shapes.geometric,calc,intersections}
\usetikzlibrary{decorations.pathmorphing}

\tikzset{
blackvertexv2/.style={circle, draw=black!100,fill=black!100,thick, inner sep=0pt, minimum size= 2.3mm},
blackvertex/.style={circle, draw=black!100,fill=black!100,thick, inner sep=0pt, minimum size= 2mm},
whitevertex/.style={circle, draw=black!100,fill=white!100,thick, inner sep=0pt, minimum size= 2mm},
grayvertex/.style={circle, draw=black!60,fill=black!40,thick, inner sep=0pt, minimum size= 2mm},
blackvertexv3/.style={regular polygon,regular polygon sides=3, draw=black!100,fill=black!100,thick, inner sep=0pt, minimum size= 2.8mm},
dummywhite/.style={circle, draw=white!100,fill=white!100,thick, inner sep=0pt, minimum size= 0.5mm},
bigblack/.style={circle, draw=black!100,fill=black!20,thick, inner sep=2pt, minimum size= 2.3mm}
}

\title{Cartesian products, shift automorphisms and hom-idempotence}
\author[1]{Richard C.\ Brewster\thanks{The author acknowledges the support of the Natural Sciences and Engineering Research Council of Canada (NSERC)[RGPIN-2023-04443], Cette recherche a \'et\'e financ\'ee par le Conseil de recherches en sciences naturelles et en g\'enie du Canada (CRSNG). [RGPIN-2023-04443]}}
\author[2]{Benjamin Moore\thanks{The author acknowledges the support of the Natural Sciences and Engineering Research Council of Canada (NSERC)[RGPIN-2025-07125], Cette recherche a \'et\'e financ\'ee par le Conseil de recherches en sciences naturelles et en g\'enie du Canada (CRSNG). [RGPIN-2025-07125]}}
\author[3]{Moritz M\"uhlenthaler}
\author[3]{Thomas Suzan\thanks{The author acknowledges the support of the Mitacs Globalink programme.}}

\affil[1]{Dept of Math and Stats, Thompson Rivers University, Kamloops, BC, Canada}
\affil[2]{Dept of Math, University of Manitoba, Winnipeg, MB, Canada}
\affil[3]{Laboratoire G-SCOP, Universit\'{e} Grenoble-Alpes, France}

\begin{document}

\maketitle

\begin{abstract}
        A graph $G$ is \emph{hom-idempotent} if its cartesian square $G \square
        G$ admits a homomorphism to $G$. Hom-idempotent graphs were
        characterized by Larose, Laviolette, and Tardif (EJC 1998) in terms of
        homomorphic equivalence to so-called \emph{normal Cayley graphs}.  A
        necessary condition for a graph to be hom-idempotent is that its core
        admits a \emph{shift automorphism}, which is an automorphism that maps
        each vertex to a neighbor. We revisit the topic of hom-idempotence and
        shift automorphisms from new viewpoints, including graph structure and
        computational complexity.
        We provide graph-theoretic characterizations of planar (resp.,
        subcubic) graphs that admit shift automorphisms that yield
        polynomial-time algorithm for recognizing graphs from these classes
        that admit shift automorphisms. As a consequence, we obtain
        polynomial-time algorithms that decide whether a planar (resp.,
        subcubic) core is hom-idempotent. We complement this result by showing
        that deciding whether a graph admits a shift automorphism is
        NP-complete on graphs of maximum degree 9. Finally, we provide a short
        and simple proof of the result of Larose Laviolette, and Tardif, that
        no Kneser graph is hom-idempotent using the no-homomorphism lemma of
        Albertson and Collins. As a by-product, we obtain an improved upper
        bound on the ultimate independence ratio of Kneser graphs.
\end{abstract}

\section{Introduction}
\label{sec:intro}

Given a graph product, it is interesting to ask what properties of the product can be determined from the factors.  For example, for the cartesian product (definitions are provided in Section~\ref{sec:prelim}) $\chi(G \square H) = \max\{ \chi(G), \chi(H) \}$, which is due to Sabidussi~\cite[Lemma 2.6]{Sabidussi:57}.  The proof follows from the fact that for complete graphs, the following homomorphism property holds: $K_n \square K_n \to K_n$. Thus if $n = \max\{ \chi(G), \chi(H) \}$, then both $G$ and $H$ admit a homomorphism to $K_n$ from which we conclude $G \square H \to K_n \square K_n \to K_n$. This inspires the question for which graph $G$ do we have $G \square G \to G$, i.e., which graphs $G$ are \emph{hom-idempotent}?  This question is answered Larose, Laviolette, and Tardif~\cite{LLT:98} in terms of homomorphic equivalence of $G$ to a so-called \emph{normal Cayley graph}. Indeed their work was inspired by~\cite{HHP:95,HYZ:94} in which the ultimate independence ratio is studied. A necessary condition for a graph to be hom-idempotent is that its core admits a \emph{shift automorphism}, which is an automorphism that maps each vertex to a neighbor. We revisit the topic of hom-idempotence and shift automorphisms from new viewpoints, including graph structure and computational complexity.  

It was observed by Albertson and Collins that, in contrast to the complete graph $K_n$,  the Kneser graph $K(5, 2)$ (the \emph{Petersen graph}) is not hom-idempotent~\cite{AC:85}. More generally, they showed that for any integer $m > n$, there is no homomorphism from $K(5, 2)^{m}$ to $K(5,2)^{n}$, where $G^{m}$ denotes the $m$-th cartesian power of a graph $G$. That is, the Peterson graph is not \emph{weakly hom-idempotent}. They proved this by considering the independence ratio of the Petersen graph and invoking their now well-known ``no-homomorphism lemma''. Later, Larose, Laviolette, and Tardif~\cite{LLT:98} showed that no Kneser graph is weakly hom-idempotent by using non-trivial properties of their automorphism group. In particular, they remark that the methods used by Albertson and Collins (i.e., the no homomorphism lemma) ``do not generalize easily to all Kneser graphs''~\cite[Section 1.5]{LLT:98}. Torres and Valencia-Pabon showed that almost all Schrijver graphs (subgraphs of Kneser graphs with the same chromatic number) are not hom-idempotent~\cite{TVP:17}. In Section~\ref{sec:kneser}, we obtain a general upper bound on the independence number of cartesian products of Kneser graphs, which may be of independent interest. This upper bound allows us to compute an improved upper bound on the ultimate independence ratio of Kneser graphs, which matches the lower bound for the Petersen graph.  As a by-product, we obtain a short and elementary proof that Kneser graphs are not weakly hom-idempotent using the no-homomorphism lemma of Albertson and Collins~\cite[Theorem 2]{AC:85}. 

We then investigate shift automorphisms and hom-idempotence in various graph classes. This extends the work of Larose, Laviolette, and Tardif, who considered cartesian product graphs in~\cite{LLT:98}. They showed that if a cartesian product graph is a core, then is hom-idempotent if and only if all factors are hom-idempotent. Similarly, they showed that a cartesian product graph admits a shift if and only if at least one of its factors does. An analogous property of the latter result for graph homomorphisms and the categorical product (Hedetniemi's conjecture) has captivated graph theorist for several decades, but has recently been disproved by Shitov~\cite{Shitov:19}.
In Section~\ref{sec:hardness} we show that it is \NP-complete to decide whether a given graph admits a shift automorphism, even for graphs of maximum degree 9. This is in line with the complexity of deciding whether a graph admits other types of restricted graph automorphisms, such as a fixed-point-free automorphism~\cite{Lubiw:81}. However, testing whether a graph admits a general non-trivial automorphism can be done in polynomial time on bounded-degree graphs~\cite{L:82}. 

Finally, we turn our attention to graph-theoretic characterizations of graphs of maximum degree three (\emph{subcubic graphs}) and planar graphs that admit a shift automorphism. These characterizations yield poly\-nomial-time algorithms that decide whether a subcubic (resp., planar) graph admits a shift automorphism. Notice that the algorithmic result for subcubic graphs complements the hardness result for graphs of maximum degree~9. As a corollary, we provide a characterization of connected subcubic (respectively planar) cores that are hom-idempotent. 

\section{Preliminaries}
\label{sec:prelim}

All graphs we consider in this article are undirected and finite. Let $G$ and $H$ be two graphs. The \emph{cartesian product} $G \square H$ is the graph on the vertex set $V(G) \times V(H)$ and two vertices $(u_1, v_1)$ and $(u_2, v_2)$ of $G \square H$ are adjacent if $u_1 = u_2$ and $v_1v_2 \in E(H)$ or $v_1 = v_2$ and $u_1 u_2 \in E(G)$. For $n \geq 1$, we formally denote by $G^{n}$, the cartesian product with of $G$ with itself applied $n$ times, and call this the \emph{$n$-fold cartesian product} of $G$.  A \emph{matching} is a subset $M$ of edges of a graph, such that no two edges of $M$ share a vertex. A  matching $M$ is \emph{perfect} if each vertex of the graph is incident to one edge of $M$. For a subset $C \subseteq V(G)$ of vertices, we denote by $G[C]$ the subgraph of $G$ induced by $C$. Furthermore, we denote by $K_n$ (resp., $K_{m, n}$) the complete graph on $n$ vertices (resp., the complete bipartite graph with bipartition $V(K_{m,n}) = V_1 \cup V_2$, where $|V_1| = m$ and $|V_2| = n$).

\paragraph{Graph homomorphisms and shifts.}
Let $G$ and $H$ be graphs. A \emph{homomorphism} from $G$ to $H$ is a mapping $\phi: V(G) \to V(H)$, such that if $uv \in E(G)$, then $\phi(u)\phi(v) \in E(H)$. We will write $G \to H$ if $G$ admits a homomorphism to $H$. 
A graph $G$ is \emph{hom-idempotent} if $G^2 = G \square G \to G$. Furthermore, $G$ is weakly hom-idempotent if there is some $n \geq 1$, such that $G^{n+1} \to G^n$.
A \emph{graph automorphism} is a graph homomorphism $\phi: G \to G$ that is an isomorphism, that is, $\phi : V(G) \to V(G)$ is a bijection and necessarily $uv$ is an edge of $G$ if and only if $\phi(u)\phi(v)$ is an edge of $G$. We denote by $\Aut(G)$ the group of automorphisms of $G$. A graph automorphism $\phi: G \to G$ is a \emph{shift} (automorphism) if for each vertex $u$ of $G$, we have that $u\phi(u)$ is an edge of $G$. 

Two graphs $G$ and $H$ are \emph{homomorphically equivalent} if $G \to H$ and $H \to G$, denoted $G \leftrightarrow H$. A graph $G$ is a \emph{core} if every homomorphism $G \to G$ is an automorphism. For a graph $G$, among the subgraphs $H \subseteq G$ such that $G \to H$, there is a unique (up to isomorphism) inclusion minimal subgraph which is necessarily a core.
We denote this subgraph by $G^\bullet$ and call it \emph{the core of $G$}. Clearly, $G \leftrightarrow G^\bullet$.

Given a shift automorphism $\sigma$ of $G$ and a vertex $u \in V(G)$, define the \emph{orbit of $u$ under $\sigma$} to be the sequence 
\[
u=u_0, u_1 = \sigma(u_0), u_2 = \sigma(u_1), \dots, u_{r-1} = \sigma(u_{r-2}), u_0 = \sigma(u_{r-1}),
\]
where $r$ is the minimum positive integer with the property $u_0 = \sigma^r(u_0)$.  Clearly, $u_0, u_1, \dots, u_{r-1}, u_0$ is a cycle in $G$.  We call the cycle an \emph{orbit of $\sigma$}.  When performing calculations on the indices of orbit we naturally work modulo $r$. Given an edge $e=uv$ of a graph $G$ and a shift automorphism $\sigma$, the \emph{image of $e$ under $\sigma$} is the set of edges 
\[
e=uv, \sigma(e)=\sigma(u)\sigma(v), \sigma^2(e)=\sigma^2(u)\sigma^2(v), \dots, \sigma^t(e)=\sigma^t(u)\sigma^t(v), \dots, e=uv. 
\]

\begin{figure}
	\begin{center}
		\begin{subfigure}[t]{0.4\linewidth}
			\centering\begin{tikzpicture}
				\node[blackvertex,label=above:$u_0$] (u0) {};
				\node[blackvertex,label=above:$u_1$,below right of=u0] (u1) {};
				\node[blackvertex,label=below:$u_2$,below left of=u1] (u2) {};

				\node[blackvertex,label=above:$v_0$,right=7em of u0] (v0) {};
				\node[blackvertex,label=below:$v_1$,below left of=v0] (v1) {};
				\node[blackvertex,label=below:$v_2$,below right of=v1] (v2) {};

                \draw[thick] (u0) -- (u1) -- (u2) -- (u0) -- (v0) -- (v1) -- (v2) -- (v0);
                \draw[thick] (u1) -- (v1) (u2) -- (v2);

			\end{tikzpicture}
			\caption{$L_3$\label{fig:L3}}
		\end{subfigure}
		\begin{subfigure}[t]{0.4\linewidth}
			\centering\begin{tikzpicture}
				\node[blackvertex,label=above:$u_0$] (u0) {};
				\node[blackvertex,label=above:$u_1$,below right of=u0] (u1) {};
				\node[blackvertex,label=below:$u_2$,below left of=u1] (u2) {};

				\node[blackvertex,label=above:$v_0$,right=7em of u0] (v0) {};
				\node[blackvertex,label=below:$v_1$,below left of=v0] (v1) {};
				\node[blackvertex,label=below:$v_2$,below right of=v1] (v2) {};
                \node[above=1.5em of v0] (z) {};

                \draw[thick] (u0) -- (u1) -- (u2) -- (u0) -- (v0) -- (v1) -- (v2) -- (v0);
                \draw[thick] (u1) -- (v1) (u2) -- (v2) (u1) -- (v0) (u2) -- (v1);

				\draw[thick] (u0) to[out=30,in=165] (z.center) to[out=345,in=60] (v2);
			\end{tikzpicture}
			\caption{$DL_3$\label{fig:DL3}}
		\end{subfigure}
	\end{center}
	\caption{The two graphs $L_3$ and $DL_3$.\label{fig:prism3}}
\end{figure}
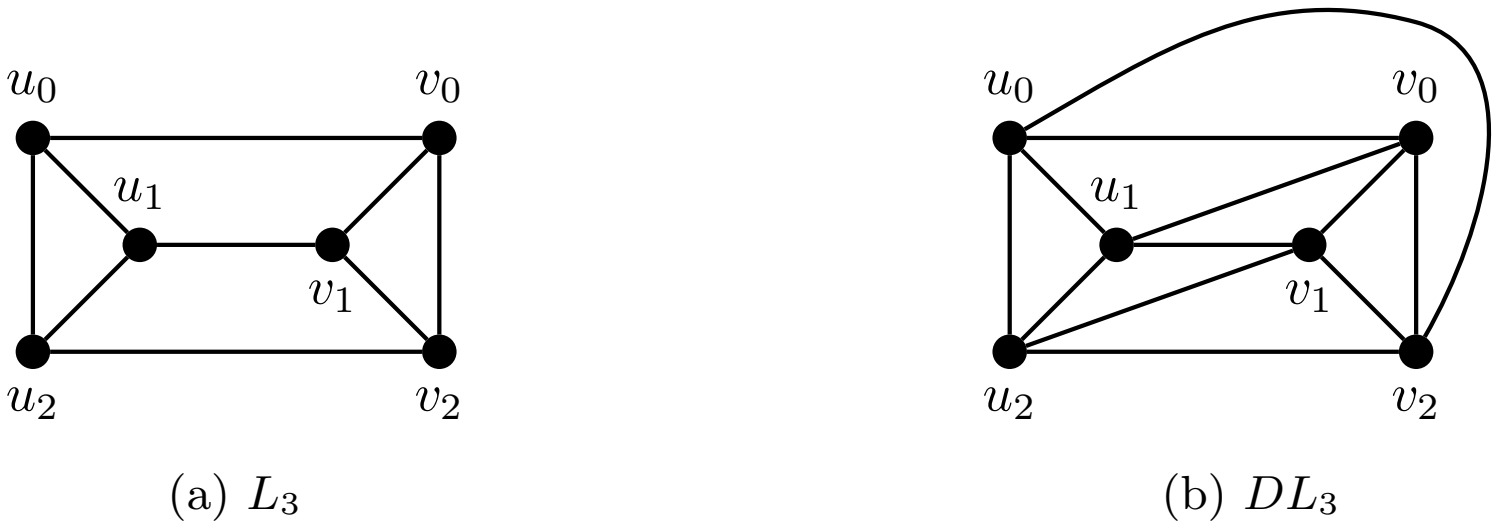

\paragraph{Prisms, ladders, and Cayley graphs.}
We recall the following standard definitions. Let $\Gamma$ be a finite group and let $S \subseteq \Gamma \setminus \{e_\Gamma\}$ satisfying
$S = S^{-1}$. The \emph{Cayley graph} (on $\Gamma$ with connection set $S$), denoted $\mathrm{Cay}(\Gamma,S)$, is the graph with vertex set $\Gamma$, where two vertices $g,h \in \Gamma$ are adjacent
if and only if $g^{-1}h \in S$. A Cayley graph is \emph{normal} if $S$ is closed under conjugation, i.e., $S = g^{-1}Sg$ for all $g \in \Gamma$.
Consider the disjoint union of two cycles $C_1$ and $C_2$, each of length $\ell \geq 3$. Let $V(C_1) = \{ u_0, u_1, \ldots, u_{\ell-1} \} $ and $V(C_2) = \{ v_0, v_1, \ldots, v_{\ell-1} \}$, where the indices correspond to the order of the vertices on each cycle. For $\ell \geq 3$, the  \emph{$\ell$-prism $L_\ell$} is the graph obtained from $C_1 \cup C_2$ by adding the perfect matching $\{u_iv_i\}_{0 \leq i < \ell}$. The \emph{$\ell$-prism with diagonals $DL_{\ell}$} is the graph obtained from the $\ell$-prism by adding the diagonals $\{u_{i}v_{i+1 \pmod \ell}\}_{0 \leq i < \ell}$. \Cref{fig:prism3} shows the graphs $L_3$ and $DL_3$. The \emph{M\"obius ladder} $M_\ell$ is obtained from a cycle on the vertices $v_0, v_1, \ldots, v_{2\ell-1}$ by adding ``rungs'' $\{ v_i v_{i+\ell}\}_{0 \leq i < \ell}$. We remark that the prism, the prism with diagonals, and the M\"{o}bius ladder are all Cayley graphs on Abelian groups, namely, $(\mathbb{Z_\ell} \times \mathbb{Z}_2, \{ (\pm 1,0), (0,1) \})$, $(\mathbb{Z}_{2\ell}, \{ \pm 1, \pm 2 \})$, and $(\mathbb{Z}_{2\ell}, \{ \pm 1, \ell \})$, respectively.

For $k \geq 1$, the \emph{ladder graph} is obtained from two paths $u_0, u_1, \ldots, u_{k-1}$ and $v_0, v_1, \ldots, v_{k-1}$ by joining, for $0 \leq i < k$, the vertices $u_i$ and $v_i$ by an edge. A graph of maximum degree three is called \emph{subcubic}.

\paragraph{Shift automorphisms and hom-idempotence.}
Hahn, Hell and Poljak showed that any normal Cayley graph is hom-idempotent, which implies in particular that Cayley graphs on Abelian groups are hom-idempotent~\cite{HHP:95}. Larose, Laviolette, and Tardif and, independently, Perles then obtained a complete characterization, showing that a graph is hom-idempotent if and only if it is homomorphically equivalent to a normal Cayley graph~\cite[Theorem 1.2]{LLT:98}. In fact, their proof exhibits a particular Cayley graph, namely the one on the automorphisms of the core of the $G$ with connection set the shift automorphisms of the core of $G$. So if the core of a non-trivial graph $G$ admits no shift, then $G$ cannot be hom-idempotent. 
In~\cite{Verret:09}, Verret studied shift automorphisms of Cayley graphs and determined for any finite group the minimum size of a connection set, such that the corresponding Cayley graph admits no shift. 
Shifts are also a special case of adjacency automorphisms, which map each vertex to itself or a neighbor~\cite{Zgrablic:98}.

\begin{figure}
    \centering\begin{subfigure}[t]{0.4\linewidth}
        \centering
        \begin{tikzpicture}
            \node[blackvertexv2] at (90+0*40:2cm) (v0) [label = above:$v_{0}$] {};
            \node[blackvertexv2] at (90+1*40:2cm) (v1) [label = above:$v_{1}$] {};
            \node[blackvertexv2] at (90+2*40:2cm) (v2) [label = left:$v_{2}$] {};
            \node[blackvertexv2] at (90+3*40:2cm) (v8) [label = left:$v_{8}$] {};
            \node[blackvertexv2] at (90+4*40:2cm) (v7) [label = below:$v_{7}$] {};
            \node[blackvertexv2] at (90+5*40:2cm) (v6) [label = below:$v_{6}$] {};
            \node[blackvertexv2] at (90+6*40:2cm) (v5) [label = right:$v_{5}$] {};
            \node[blackvertexv2] at (90+7*40:2cm) (v4) [label = right:$v_{4}$] {};
            \node[blackvertexv2] at (90+8*40:2cm) (v3) [label = above:$v_{3}$] {};
            \draw[thick,black] (v3)--(v4)--(v5)--(v6)--(v7)--(v8)--(v3);
            \draw[thick,black] (v0)--(v1)--(v2)--(v0);
            \draw[thick,black] (v0)--(v3);
            \draw[thick,black] (v0)--(v6);
            \draw[thick,black] (v1)--(v7);
            \draw[thick,black] (v2)--(v8);
            \draw[thick,black] (v1)--(v4);
            \draw[thick,black] (v2)--(v5);
            \draw[thick,black] (v3)--(v6);
            \draw[thick,black] (v4)--(v7);
            \draw[thick,black] (v5)--(v8);
        \end{tikzpicture}
        \caption{}
    \end{subfigure}
    \begin{subfigure}[t]{0.4\linewidth}
    \centering
	\begin{tikzpicture}
		\node[blackvertexv2] at (90+0*40:2cm) (v0) {};
		\node[blackvertexv2] at (90+1*40:2cm) (v1) {};
		\node[blackvertexv2] at (90+2*40:2cm) (v2) {};
		\node[blackvertexv2] at (90+3*40:2cm) (v8) {};
		\node[blackvertexv2] at (90+4*40:2cm) (v7) {};
		\node[blackvertexv2] at (90+5*40:2cm) (v6) {};
		\node[blackvertexv2] at (90+6*40:2cm) (v5) {};
		\node[blackvertexv2] at (90+7*40:2cm) (v4) {};
		\node[blackvertexv2] at (90+8*40:2cm) (v3) {};
		\draw[thick,black] (v3)--(v4)--(v5)--(v6)--(v7)--(v8)--(v3);
		\draw[thick,black] (v0)--(v1)--(v2)--(v0);
		\draw[thick,black] (v0)--(v3);
		\draw[thick,black] (v2)--(v8);
		\draw[thick,black] (v4)--(v7);

		\draw[black,thick,name path=boundary] ($(v2)-(2em,-6.5em)$) rectangle ($(v6)+(6em,-2em)$);

		\path[name path=v85] (v8) -- ($(v8) + (-3em,0em)$);
		\path[name path=v58] (v5) -- ($(v5) + (4em,0em)$);
		\path[name path=v17] (v1) -- ($(v1) + (0em,4em)$);
		\path[name path=v71] (v7) -- ($(v7) + (-2.5em,-3em)$);
		\path[name path=v06] (v0) -- ($(v0) + (0em,3em)$);
		\path[name path=v60] (v6) -- ($(v6) + (-2.5em,-3em)$);
		\path[name path=v36] (v3) -- ($(v3) + (0em,5em)$);
		\path[name path=v63] (v6) -- ($(v6) + (4em,-3em)$);
		\path[name path=v25] (v2) -- ($(v2) + (-4em,0em)$);
		\path[name path=v52] (v5) -- ($(v5) + (4em,5em)$);
		\path[name path=v14] (v1) -- ($(v1) + (-5em,0em)$);
		\path[name path=v41] (v4) -- ($(v4) + (4em,6em)$);

		\tikzset{name intersections={of=v85 and boundary, by=e85}}
		\tikzset{name intersections={of=v58 and boundary, by=e58}}
		\tikzset{name intersections={of=v17 and boundary, by=e17}}
		\tikzset{name intersections={of=v71 and boundary, by=e71}}
		\tikzset{name intersections={of=v06 and boundary, by=e06}}
		\tikzset{name intersections={of=v60 and boundary, by=e60}}
		\tikzset{name intersections={of=v36 and boundary, by=e36}}
		\tikzset{name intersections={of=v63 and boundary, by=e63}}
		\tikzset{name intersections={of=v25 and boundary, by=e25}}
		\tikzset{name intersections={of=v52 and boundary, by=e52}}
		\tikzset{name intersections={of=v14 and boundary, by=e14}}
		\tikzset{name intersections={of=v41 and boundary, by=e41}}

		\draw[black,thick] (v8) -- (e85) node[pos=1,label=left:$d$] {};
		\draw[black,thick] (v5) -- (e58) node[pos=1,label=right:$d$] {};

		\draw[black,thick] (v1) -- (e17) node[pos=1,label=above:$a$] {};
		\draw[black,thick] (v7) -- (e71) node[pos=1,label=below:$a$] {};

		\draw[black,thick] (v0) -- (e06) node[pos=1,label=above:$b$] {};
		\draw[black,thick] (v6) -- (e60) node[pos=1,label=below:$b$] {};

		\draw[black,thick] (v3) -- (e36) node[pos=1,label=above:$c$] {};
		\draw[black,thick] (v6) -- (e63) node[pos=1,label=below:$c$] {};

		\draw[black,thick] (v2) -- (e25) node[pos=1,label=left:$e$] {};
		\draw[black,thick] (v5) -- (e52) node[pos=1,label=right:$e$] {};

		\draw[black,thick] (v1) -- (e14) node[pos=1,label=left:$f$] {};
		\draw[black,thick] (v4) -- (e41) node[pos=1,label=right:$f$] {};
	\end{tikzpicture}
    \caption{}
	\label{fig:torus}
    \end{subfigure}
    \caption{A $4$-regular graph that has a shift automorphism but is not vertex-transitive and an embedding of the same graph on the torus.\label{fig:orbit:different}}
\end{figure}
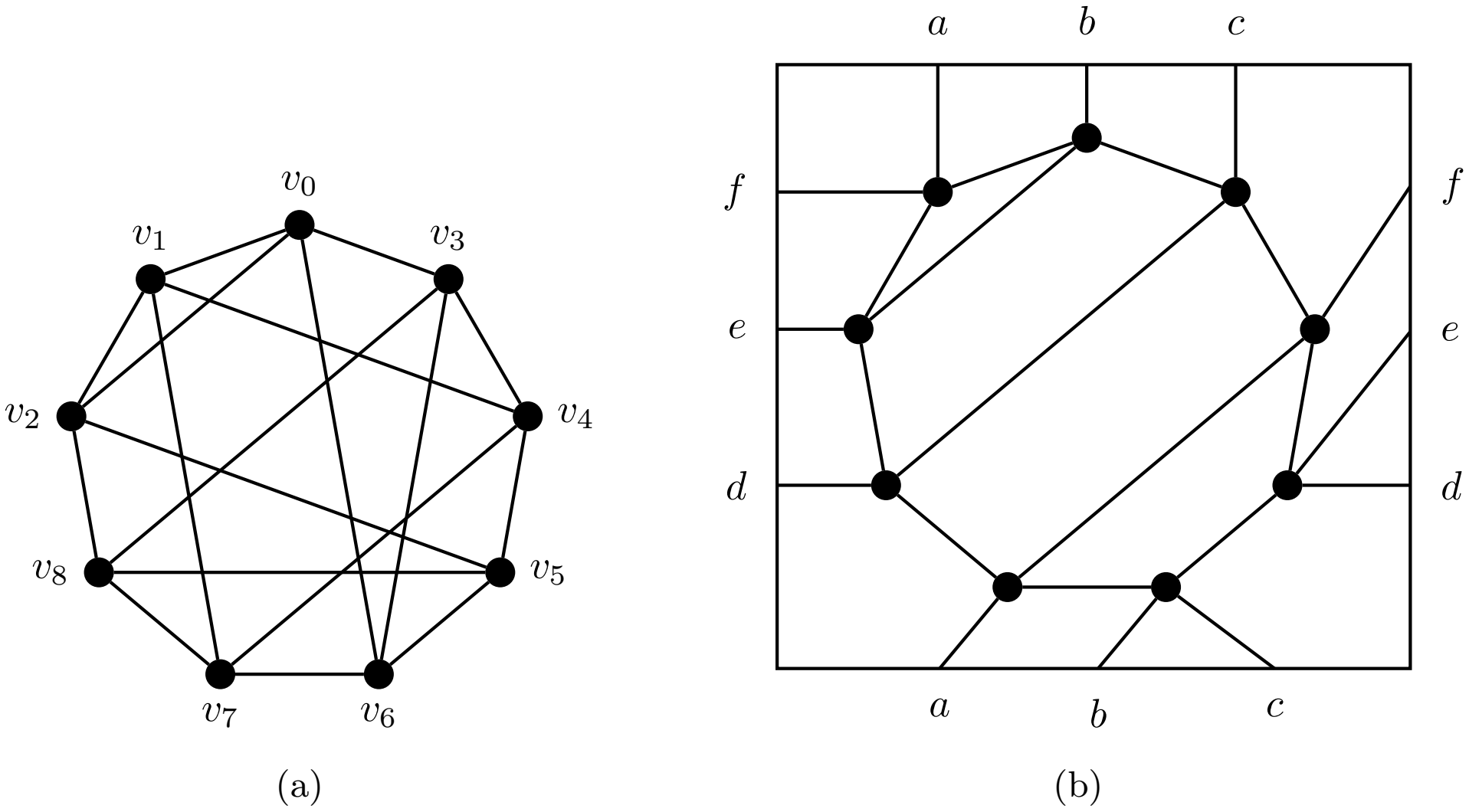

While hom-idempotence is intimately related to Cayley graphs, this is not the case for shift automorphisms. To illustrate this, \Cref{fig:orbit:different} shows a regular graph $G$ that is a core admitting a shift but is not a Cayley graph and thus not hom-idempotent.
Specifically, the map 
\[
\sigma(v_i) = 
\begin{cases}
    v_{i+1} & \mbox{ if } i=0,1,3,4,5,6,7 \\
    v_{0} & \mbox{ if } i = 2 \\
    v_{3} & \mbox{ if } i = 8
\end{cases}
\]
is a shift automorphism. Furthermore, the graph $G$ is $4$-regular, but it is not vertex transitive (and hence not a Cayley graph) since $N(v_{0}) = \{v_{1},v_{2},v_{3},v_{6}\}$ induces a two edge matching, but $N(v_{3}) = \{v_{0}, v_{4},v_{6}, v_{8}\}$ induces a single edge matching, and thus there is no automorphism taking $v_{0}$ to $v_{3}$.  
Notice that $G$ is $4$-critical and hence it is a core. By~\cite{LLT:98}, we have that $G$ is hom-idempotent if and only if $G$ is homomorphically equivalent to the Cayley graph generated by the shift automorphisms of $G$. 
Such an equivalence would imply $G$ is the core of this Cayley graph, which is 
vertex transitive and thus so is its core. Consequently, $G$ admits a shift but is not hom-idempotent. Notice furthermore, that the graph $G$ admits a crossing-free embedding on the torus and its shift $\sigma$ has orbits of different lengths. We will show in \cref{sec:planar}, that this does not occur for planar graphs, which means that our techniques for planar graphs do not easily generalize to toroidal graphs.

\paragraph{Ultimate independence ratio.} The \emph{independence ratio} $i(G)$ of a graph $G$ is defined as $\alpha(G) / |V(G)|$, where $\alpha(G)$ denotes the maximum size of an independent set of $G$. The \emph{ultimate independence ratio} $I(G)$ of $G$ is the limit $k \to \infty$ of $i(G^{k})$. Hahn, Hell and Poljak showed in \cite{HHP:95} that $1/\chi(G) \leq I(G) \leq 1/\chi_f(G)$, where $\chi(G)$ (resp., $\chi_f(G)$) denotes the chromatic (resp., fractional chromatic) number of $G$. This implies in particular that $I(G) = 1/\chi(G)$ for perfect graphs. A better lower bound was given by Zhu~\cite{Zhu:96}, who showed that $1/\chi_c(G) \leq I(G)$, where $\chi_c(G)$ is the circular chromatic number\footnote{Originally called the \emph{star chromatic number} when introduced by Vince.} of $G$. Hom-idempotence is helpful for determining the ultimate independence ratio in the following sense.

\begin{proposition}[{\cite[Corollary 3.5]{HYZ:94}}]
    Let $G$ be a hom-idempotent core. Then $I(G) = i(G)$.
\end{proposition}
Furthermore, $i(G \square G) = i(G)$ holds for Cayley graphs of Abelian groups~\cite{HYZ:94}. We show that for subcubic graphs that are cores, the only one that is hom-idempotent is the M\"obius ladder $M_n$, where $n \geq 2$ is even (\Cref{thm:cubic:hom}). We conclude from this and the results in~\cite{HYZ:94} that the ultimate independence of these graphs is $I(M_n) = (n-1) / 2n$.
For planar graphs the situation is less clear, since there are hom-idempotent planar graphs, such that $I(G) < i(G)$. See~\cite{CKP:25} for recent results on the ultimate independence ratio of odd wheels.
In a similar fashion, the ultimate independence ratio has been studied for the categorical graph product~\cite{AL:07,BNR:96}

\section{Weak hom-idempotence and the (ultimate) independence ratio of Kneser graphs} \label{sec:kneser}

Using the no homomorphism lemma, Albertson and Collins~\cite{AC:85} showed that the Petersen graph, which is the Kneser graph $K(5, 2)$, is not weakly hom-idempotent. Furthermore, Nowakowski and Rival showed that for $n = 2k + 1$ or $n > 3k$, the Kneser graph $K(n,k)$ is not weakly hom-idempotent~\cite{NR:88}.
These results were later generalized by Larose, Laviolette and Tardif, who showed that no Kneser graph is weakly hom-idempotent~\cite[Corollary 5.5]{LLT:98}. In particular, they remark that the methods used by Albertson and Collins (i.e., the no homomorphism lemma) ``do not generalize easily to all Kneser graphs''~\cite[Section 1.5]{LLT:98}. We provide a short elementary proof of~\cite[Corollary 5.5]{LLT:98} using the no-homomorphism lemma. Our proof implies an upper bound on the independence number of cartesian powers of Kneser graphs that may be of independent interest.

\begin{theorem}
\label{thm:kneser}
    Let $K^p(n, k)$ be the $p$-th cartesian power of the Kneser graph $K(n, k)$ where $p \geq 1$ and $n > 2k \geq 4$. Then $K^{p+1}(n, k) \nto K^p(n, k)$.
\end{theorem}
\begin{proof}
Clearly, cartesian products of vertex transitive graphs are vertex transitive~\cite{gr:2001}, so $K^p(n, k)$ is vertex transitive for any $p \geq 1$. We let $\alpha_p := \alpha(K^p(n, k))$ and $v_p := |V(K^p(n, k))| = |V(K(n, k))|^p$. Consider a maximum independent set $S$ in the product $K^p(n, k) \square K(n, k)$. For $y \in V(K(n,k))$, we call the subgraph of $K^{p+1}(n,k)$ induced by $V^p(n,k) \times \{ y \}$ the \emph{slice} (associated with $y$). Observe for $yy' \in E(K(n,k))$, we have $\{ x : (x,y) \in S \} \cap \{ x : (x,y') \in S\} = \emptyset$. Since $K(n,k)$ has the property any two maximum independent sets contain a common vertex, we observe that the number of slices containing $\alpha_p$ vertices of $S$ is at most $\alpha_1$.  All other slices contain at most $\alpha_p-1$ vertices of $S$.
We conclude that $\alpha(K^{p+1}(n, k)) \leq \alpha_p\alpha_1 + (\alpha_p -1)(v_1 - \alpha_1)$. By the no homomorphism lemma, if $K^{p+1}(n, k) \to K^p(n, k)$, then $\alpha_{p+1} / v_{p+1} \geq \alpha_p / v_p$, so we have
\begin{eqnarray*}
        & \frac{\alpha_1\alpha_p + (v_1-\alpha_1)(\alpha_p - 1)}{v_{p+1}} &\geq  \frac{\alpha_{p+1}}{v_{p+1}} \geq \frac{\alpha_p}{v_p} \\
        \Rightarrow & \frac{\alpha_1 \alpha_p + v_1\alpha_{p} - \alpha_1\alpha_p -v_1 + \alpha_1}{v_1 \alpha_p} & \geq  1 \\
        \Leftrightarrow & \frac{v_1\alpha_{p} - (v_1 - \alpha_1)}{v_1\alpha_{p}} & \geq 1
\end{eqnarray*}
Noticing that $\alpha_1 = \binom{n-1}{k-1} < \binom{n}{k} = v_1$, we obtain a contradiction, so $K^{p+1}(n, k) \nto K^p(n, k)$.
\end{proof}

From the recursive bound on $\alpha(K^p(n, k))$ in the proof of \Cref{thm:kneser}, we obtain the following general bound on the independence number of cartesian powers of Kneser graphs.

\begin{corollary}
    \label{cor:kneser:independence}
    For $p \geq 1$ and $n > 2k \geq 4$, we have
        $\alpha(K^p(n, k)) \leq v_p - (v_1 - \alpha_1) (v_{p}-1) / (v_1 -1)$,
    where $v_p = \binom{n}{k}^p$ and $\alpha_1 = \binom{n-1}{k-1}$.
\end{corollary}
\begin{proof}
    For $p=1$, we obtain $\alpha(K(n, k)) \leq \alpha_1 = \binom{n-1}{k-1}$.
    Using the recursive bound on $\alpha_p$ from the proof of \cref{thm:kneser}, we obtain the following expression for $\alpha_p$ for $p \geq 2$:
    \begin{eqnarray*}
            \alpha_{p} & \leq & \alpha_1 \alpha_{p-1} + (v_1 - \alpha_1)(\alpha_{p-1}-1)  \\
                    &= & v_1\alpha_{p-1} - (v_1 - \alpha_1) \\
                    & \leq & v_1(v_1 \alpha_{p-2} - (v_1 - \alpha_1)) - (v_1 - \alpha_1) \\
                    & \leq & v_p - (v_1 - \alpha_1) \sum_{i=0}^{p-1} v_1^i \\
                    &= & v_p - \frac{(v_1 - \alpha_1) (v_{p}-1)}{v_1 -1}
    \end{eqnarray*}        
    \end{proof}
In particular, for squares of Kneser graphs $K(n, 2)$, that is $k = p = 2$, we obtain
\[
        \alpha(K^2(n, 2)) \leq \binom{n}{2}^2 - \frac{\binom{n}{2}(1-\frac{2}{n})(\binom{n}{2}^2 - 1)}{\binom{n}{2}-1} = \frac{(n - 1) (n^2 - 2 n + 2)}{2} \leq \frac{n^3}{2} \enspace.
\]
Bre{\v{s}}ar and Valencia-Pabon give a better asymptotic bound of $\alpha(K^2(n, 2)) \leq \frac{3n^3}{8}$ for this case~\cite{BVP:19}. Their precise bound given in \cite[Theorem 6]{BVP:19} is better, except for $n=5$, where our bound is exact ($\alpha(K^2(5, 2))=34$). It seems that the ratio of our bound and theirs is at most 4/3 for any $n \geq 3$. Furthermore, \cref{cor:kneser:independence} gives $\alpha(K(n, k)) \leq \alpha_1 = \binom{n-1}{k-1}$, which is tight. Since our bound holds for any relevant set of parameters $n, k, p$, it allows us to get an upper bound on the ultimate independence ratio of Kneser graphs.

\begin{theorem} \label{thm:ultimate:kneser}
    Let $n > 2k$. Then
\[
I(K(n, k)) \leq \frac{\binom{n-1}{k-1}-1}{\binom{n}{k}-1}\enspace.
\]
    
\end{theorem}
\begin{proof}
    We prove the first inequality using \Cref{cor:kneser:independence}.
    \begin{eqnarray*}
    \frac{\alpha_p}{v_p} & \leq &  \frac{\binom{n}{k}^p}{\binom{n}{k}^p} -\frac{ \left( \binom{n}{k} - \binom{n-1}{k-1} \right)\left( \binom{n}{k}^p -1\right)}{\binom{n}{k}^p (\binom{n}{k}-1)} \\
	& = & 1 -\frac{ \left( \binom{n-1}{k} + \binom{n-1}{k-1} - \binom{n-1}{k-1} \right)\left( \binom{n}{k}^p -1\right)}{\binom{n}{k}^p (\binom{n}{k}-1)} \\
	& = &  1 -\frac{ \binom{n-1}{k} \left( \binom{n}{k}^p -1\right)}{\binom{n}{k}^p (\binom{n}{k}-1)} \\
	& = &  1 -\frac{ \binom{n-1}{k} }{ (\binom{n}{k}-1)} + \frac{\binom{n-1}{k}}{\binom{n}{k}^p (\binom{n}{k}-1)} 
    \end{eqnarray*}
    We obtain the worst value at the limit $p \to \infty$, so
    \[
        I(K(n, k)) \leq \lim_{p \to \infty} 1 -\frac{ \binom{n-1}{k} }{ (\binom{n}{k}-1)} + \frac{\binom{n-1}{k}}{\binom{n}{k}^p (\binom{n}{k}-1)} = 1 - \frac{ \binom{n-1}{k}}{\binom{n}{k}-1} = \frac{\binom{n}{k}-1 - \binom{n-1}{k}}{\binom{n}{k}-1} = \frac{\binom{n-1}{k-1}-1}{\binom{n}{k}-1}    
    \]
\end{proof}

From a simple calculation and by observing that $\binom{n-1}{k-1} = k\binom{n}{k}/n$, we obtain that the bound from \Cref{thm:ultimate:kneser} is strictly better than the one obtained from the fractional chromatic number $I(K(n, k)) \leq 1/ \chi_f(K(n, k)) = k/n$.
For $k=2$, the bound from \Cref{thm:ultimate:kneser} simplifies to
\[
	I(K(n,2)) \leq \frac{\binom{n-1}{1}-1}{\binom{n}{2}-1} = \frac{2(n-2)}{n(n-1)-2} = \frac{2(n-2)}{(n+1)(n-2)} = \frac{2}{n+1}\enspace.
\]
Similarly, for $k=3, 4$, we obtain $I(K(n,3)) \leq \frac{3n}{n^2+2}$ and $I(K(n, 4)) \leq \frac{4(n^2-2n+3)}{(n+1)(n^2-3n+6)}$. 

It is known $I(K(n,k))$ belongs to the interval
    \[
        \frac{1}{n-2k+2} = \frac{1}{\chi(K(n,k))} \stackrel{\cite{Chen:11}}{=} \frac{1}{\chi_c(K(n,k))} \leq I(K(n, k) \stackrel{\ref{thm:ultimate:kneser}}{\leq} \frac{\binom{n-1}{k-1}-1}{\binom{n}{k}-1} < \frac{1}{\chi_f(K(n,k))} = \frac{k}{n}\enspace.
    \]
We have equality for two special cases. First, from \cref{thm:ultimate:kneser}, we conclude that the ultimate independence ratio of the Petersen graph is $I(K(5, 2)) = 1/3 = 1/\chi(K(5, 2))$. Considering the case $n=2k$, which is not covered by \cref{thm:ultimate:kneser}, a simple calculation\footnote{Notice that $K(2k, k)^p$ is the union of $(\binom{2k}{k}/2)^p$ cubes of dimension $p$.} yields $\alpha(K(2k, k)^p) = \binom{2k}{k}^p/2$, so we obtain $I(K(2k, k)) = 1/2 = 1/\chi(K(2k, k)) = 1/\chi_f(K(2k,k))$. 

\section{Hardness of deciding shift automorphisms}
\label{sec:hardness}

In~\cite{Lubiw:81}, Lubiw establishes many hardness results for variations of the graph isomorphism problem. Specifically, she established that testing if a graph admits a fixed-point free automorphism is \NP-complete.  We modify this proof to establish the following problem is \NP-complete.

\medskip
\begin{tabular}{ll}
	\multicolumn{2}{l}{\textsc{Shift Automorphism}} \\
     \textbf{Instance} & Graph $G=(V,E)$. \\
     \textbf{Question} & Does $G$ admit a shift automorphism?
\end{tabular}

\begin{theorem}
    \label{thm:shift:hardness}
    \textsc{Shift Automorphism} is \NP-complete, even when restricted to graphs of degree at most $9$.
\end{theorem}

We prove \Cref{thm:shift:hardness} by a reduction from the problem \textsc{$3$-Bounded Occurrence Monotone 1-in-3 SAT}, which is known to be \NP-complete~\cite{DENMAN20091655}.

\medskip
\begin{tabular}{lp{0.8\linewidth}}
	\multicolumn{2}{l}{\textsc{$3$-Bounded Occurrence Monotone 1-in-3 SAT}} \\
     \textbf{Instance} & Set $X$ of variables, set $\mathcal{C}$ of clauses, such that every clause $C \in \mathcal{C}$ contains exactly $3$ positive literals and each variable $x \in X$ appears in at most $3$ clauses. \\
     \textbf{Question} & Is there a truth assignment $\phi: X \to \{\text{TRUE}, \text{FALSE}\}$ such that every clause contains exactly one true literal?
\end{tabular}
\smallskip

The rest of this section is dedicated to the proof of \Cref{thm:shift:hardness}.
Let $\Phi$ be an instance of \textsc{$3$-Bounded Occurrence Monotone 1-in-3 SAT} with variables $u_1, u_2, \dots, u_n$, as well as clauses $c_{1},\ldots,c_{m}$. We may assume all literals are positive, each variable appears in at most three clauses, and each variable can be assumed to be in a clause. Our goal is to construct a graph $G$, such that $G$ admits a shift automorphism if and only if $\Phi$ is a Yes-instance. For each variable $u_i$ we construct a truth setting component 
consisting of $C_6$ together with three diagonals making a $K_{3,3}$, where the labels we give to the vertices will matter so we formally define the subgraph $G_1 = (V_1, E_1)$ as:
    \begin{align*}
        V_1 &= \bigcup_{i=1}^n \{ x_i, y_i, u_i(0), u_i(1), u'_i(0), u'_i(1) \}, \\
        E_1 &= \bigcup_{i=1}^n \{ x_iu_i(0), u_i(0)u'_i(0), u'_i(0)y_i, y_iu_i(1), u_i(1)u'_i(1), u'_i(1)x_i, \\
        &\hspace{2cm} x_iy_i, u_i(0)u_i(1), u'_i(0)u'_i(1) \}\enspace.
    \end{align*}

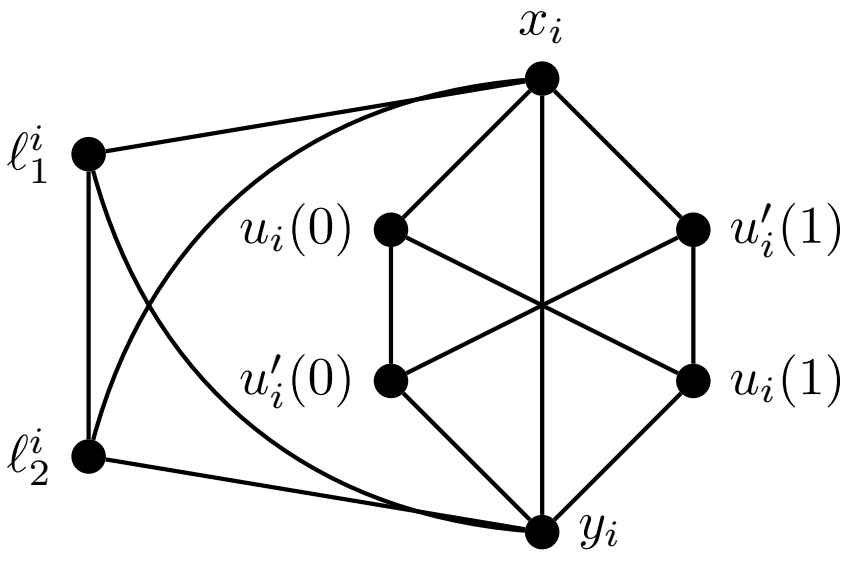
\begin{figure}
\begin{center}
    \begin{tikzpicture}
        \node[blackvertex] at (0,0) (xi) [label=above:$x_{i}$] {};
        \node[blackvertex] at (-1,-1) (u0) [label=left:$u_{i}(0)$] {};
        \node[blackvertex] at (-1,-2) (u0') [label = left:$u'_{i}(0)$] {};
        \node[blackvertex] at (0,-3) (yi) [label = right:$y_{i}$] {};
        \node[blackvertex] at (1,-2) (u1) [label = right:$u_{i}(1)$] {};
        \node[blackvertex] at (1,-1) (u1') [label = right:$u'_{i}(1)$] {};
        \node[blackvertex] at (-3,-0.5) (l1) [label = left:$\ell^{i}_{1}$] {};
        \node[blackvertex] at (-3,-2.5) (l2) [label = left:$\ell^{i}_{2}$] {};
        \draw[thick,black] (xi)--(u0)--(u0')--(yi)--(u1)--(u1')--(xi);
        \draw[thick,black] (xi)--(yi);
        \draw[thick,black] (u0)--(u1);
        \draw[thick,black] (u0')--(u1');
        \draw[thick,black] (xi)--(l1)--(l2)--(yi);
        \draw[thick,black,bend right =35] (l1) to (yi);
        \draw[thick,black,bend left =35] (l2) to (xi);
    \end{tikzpicture}
    \caption{Truth setting component $T_i$.\label{fig:truth}}
    \end{center}
\end{figure}

We add $n$ copies of $K_{2}$ to $G_1$, say $H_1, \dots, H_n$, joining $x_i$ and  $y_i$ to each vertex of the clique $H_i$. Let $V(H_{i}) = \{\ell^{i}_{1},\ell^{i}_{2}\}$ and let $T_i$ be the subgraph of $G_1$ induced by all vertices with index $i$, see \Cref{fig:truth}.

    \begin{claim}
    \label{claim:shift}
        Let $\varphi$ be a shift automorphism of $T_{i}$. Then $\varphi(x_{i}) = y_{i}$, $\varphi(y_{i}) = x_{i}$, $\varphi(\ell_{1}^{i}) = \ell_{2}^{i}$, $\varphi(\ell_{2}^{i}) = \ell_{1}^{i}$ and for $\varphi$ applied to $u_{i}(0),u_{i}(1),u_{i}'(0),u_{i}'(1)$, there the following two possibilities:
\[
    \varphi(u_i(0)) = u_{i}'(0),  \, \varphi(u_{i}'(0)) = u_{i} (0),  \, \varphi(u_{i}(1)) = u_{i}'(1), \, \text{and} \, \varphi(u_{i}'(1)) = u_{i}(1)\enspace,
\]
or
\[
 \varphi(u_{i}(0)) = u_{i}(1),  \, \varphi(u_{i}(1)) = u_{i}(0), \, \varphi(u_{i}'(0)) = u_{i}'(1), \, \text{and} \, \varphi(u_{i}'(1)) = u_{i}'(0)\enspace.
\]
Furthermore, $x_{i}$ and $y_{i}$ have degree $5$ in $T_{i}$, $u_{i}(0),u_{i}(1),u'_{i}(0),u'_{i}(1),\ell_{1}^{i},\ell_{2}^{i}$ have degree $3$.
\end{claim}
     
    \begin{proof}
        The values of the degrees are easily calculated from the construction.
        Since $\varphi$ is a shift automorphism of $T_{i}$, and $x_{i}$ and $y_{i}$ are the only vertices of degree $5$, necessarily $\varphi(x_{i}) = y_{i}$ and $\varphi(y_{i}) = x_{i}$.  Similarly, $\varphi(\ell_{1}^{i}) = \ell_{2}^{i}$ and $\varphi(\ell_{2}^{i}) = \ell_{1}^{i}$ as each must map to a neighbor of degree 3. Under a shift automorphism $u_{i}(0)$ has two possible images, either $u_{i}(1)$ or $u_{i}'(0)$. Each of these two choices admits a unique extension to precisely the two options in the statement. 
    \end{proof}

In the case where a shift automorphism of $T_{i}$ satisfies
\[
    \varphi(u_i(0)) = u_{i}'(0),  \, \varphi(u_{i}'(0)) = u_{i} (0),  \, \varphi(u_{i}(1)) = u_{i}'(1), \, \text{and} \, \varphi(u_{i}'(1)) = u_{i}(1)
\]
  we will view this as assigning FALSE to the variable $u_i$, and under the other possibility $u_i$ is TRUE. In other words, $\varphi(u_i(0))=u_{i}'(0)$ corresponds to FALSE and $\varphi(u_i(0))=u_i(1)$ corresponds to TRUE.

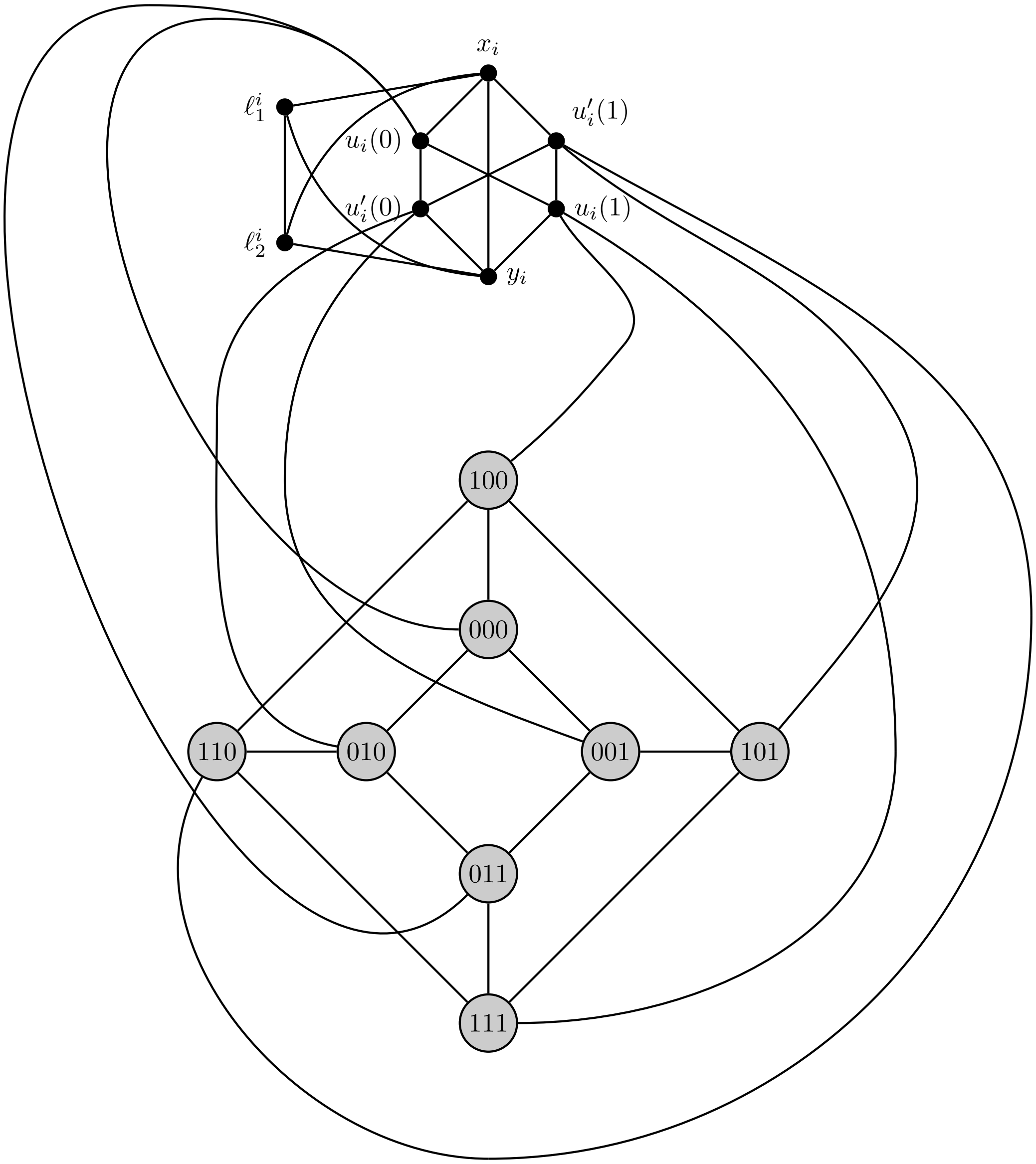
\begin{figure}
\begin{center}
    \begin{tikzpicture}[scale=0.9]
    \begin{scope}[yshift=10cm,xshift=-2cm]
        \node[blackvertex] at (0,0) (xi) [label=above:$x_{i}$] {};
        \node[blackvertex] at (-1,-1) (u0) [label=left:$u_{i}(0)$] {};
        \node[blackvertex] at (-1,-2) (u0') [label = left:$u'_{i}(0)$] {};
        \node[blackvertex] at (0,-3) (yi) [label = right:$y_{i}$] {};
        \node[blackvertex] at (1,-2) (u1) [label = right:$u_{i}(1)$] {};
        \node[blackvertex] at (1,-1) (u1') [label = above right:$u'_{i}(1)$] {};
        \node[blackvertex] at (-3,-0.5) (l1) [label = left:$\ell^{i}_{1}$] {};
        \node[blackvertex] at (-3,-2.5) (l2) [label = left:$\ell^{i}_{2}$] {};
        \draw[thick,black] (xi)--(u0)--(u0')--(yi)--(u1)--(u1')--(xi);
        \draw[thick,black] (xi)--(yi);
        \draw[thick,black] (u0)--(u1);
        \draw[thick,black] (u0')--(u1');
        \draw[thick,black] (xi)--(l1)--(l2)--(yi);
        \draw[thick,black,bend right =35] (l1) to (yi);
        \draw[thick,black,bend left =35] (l2) to (xi);
        
        \node[coordinate] at (-5,1) (d1) {};
        \node[coordinate] at (-4,0.8) (d2) {};
        
        \node[coordinate] at (2,-4) (d3) {};
        \node[coordinate] at (6,-10) (d4) {};
        
        \node[coordinate] at (-4,-5) (d5) {};
        \node[coordinate] at (-3,-6) (d6) {};
        
        \node[coordinate] at (0,-16) (d7) {};
        \node[coordinate] at (8,-8) (d7') {};
        
        \node[coordinate] at (6,-5) (d8) {};
        
    \end{scope}
    
    \begin{scope}[xshift=-2cm]
       \node[bigblack] at (0,1.8) (000) {$000$};
       \node[bigblack] at (1.8,0) (001) {$001$};
       \node[bigblack] at (0,-1.8) (011) {$011$};
       \node[bigblack] at (-1.8,0) (010) {$010$};
       \draw[thick,black] (000)--(001)--(011)--(010)--(000);
       
       \node[bigblack] at (0,4) (100) {$100$};
       \node[bigblack] at (4,0) (101) {$101$};
       \node[bigblack] at (0,-4) (111) {$111$};
       \node[bigblack] at (-4,0) (110) {$110$};
       \draw[thick,black] (100)--(101)--(111)--(110)--(100);
       
       \draw[thick,black] (000)--(100) (001)--(101) (011)--(111) (010)--(110);
    \end{scope}   
    
    \draw[thick,black] (000) to[in=180, out=180] (d2);
    \draw[thick,black] (d2) to[in=120, out=0] (u0); 
    
    \draw[thick,black] (011) to[in=180, out=225] (d1);
    \draw[thick,black] (d1) to[in=120, out=0] (u0); 
    
    \draw[thick,black] (100) to[in=230, out=40] (d3);
    \draw[thick,black] (d3) to[in=300, out=50] (u1); 
    
    \draw[thick,black] (111) to[in=270, out=0] (d4);
    \draw[thick,black] (d4) to[in=330, out=90] (u1);     

    \draw[thick,black] (010) to[in=270, out=170] (d5);
    \draw[thick,black] (d5) to[in=200, out=90] (u0'); 
    
    \draw[thick,black] (001) to[in=270, out=160] (d6);
    \draw[thick,black] (d6) to[in=220, out=90] (u0'); 

    \draw[thick,black] (110) to[in=180, out=240] (d7);
    \draw[thick,black] (d7) to[in=270, out=0] (d7');    
    \draw[thick,black] (d7') to[in=330, out=90] (u1');  
    
    \draw[thick,black] (101) to[in=300, out=50] (d8);
    \draw[thick,black] (d8) to[in=320, out=120] (u1');   
    \end{tikzpicture}
    \caption{Clause gadget for $c_\ell = \{ u_i, u_j, u_k \}$ with connections to $T_i$ shown.\label{fig:clause}}
\end{center}
\end{figure}

Now we build the clause gadget. Let $c_{\ell} = \{u_i, u_j, u_k\}$ be a clause. For each clause, we add a copy $Q_{3}^{c_{\ell}}$ of the cube $Q_3$. 
    We adopt the standard labelling $V(Q_{3}) = \{000,001,010,100,110,101,011, 111\}$, where two vertices are adjacent if they differ on exactly one coordinate. 
    
    We add edges from $Q_{3}^{c_{\ell}}$ to $T_{i},T_{j}$ and $T_{k}$ in the following manner. For a vertex $abc \in V(Q_{3}^{c_{\ell}})$:
    \begin{itemize}
        \item We add the edge $abc(u_{i}(a))$ if $b=c$, and otherwise we add the edge $abc(u'_{i}(a))$.
        \item We add the edge $abc(u_{j}(b))$ if $a =c$, and otherwise we add the edge $abc(u'_{j}(b))$.
        \item We add the edge $abc(u_{k}(c))$ if $a=b$ and otherwise we add the edge $abc(u'_{k}(c))$. 
    \end{itemize}

    Let $G$ be the resulting graph. Note that the size of $G$ is polynomial in the size of the \textsc{$3$-Bounded Occurrence Monotone 1-in-3 SAT} instance.
    We are now ready to prove the theorem. We begin with observations about $G$.

    \begin{claim}
    \label{claim:images}
        The maximum degree of $G$ is at most $9$. Further, if $\varphi$ is a shift of $G$, then for each truth setting component $T_{i}$, the image of $T_{i}$ under $\varphi$ is $T_{i}$, and further if $Q_{3}^{c_{\ell}}$ is a clause gadget, then the image of  $Q_{3}^{c_{\ell}}$ under $\varphi$ is also $Q_{3}^{c_{\ell}}$. 
    \end{claim}

    \begin{proof}
        First we observe that $G$ has max degree $9$.
        By Claim \ref{claim:shift}, the vertices that lie in $T_{i}$ have degree at most $5$ in $T_{i}$, and further the only vertices with degree $5$ are $x_{i}$ and $y_{i}$. These get no added edges to the clause gadget vertices. The vertices $\ell_{1}^{i}$ and $\ell_{2}^{i}$ also do not have any edges added to the clause gadgets, and hence have degree $3$. The vertices $u_{i}(0),u_{i}(1),u'_{i}(0),u'_{i}(1)$ each send two edges to the clause gadget for each clause to which $u_i$ belongs, and hence they have degree at most $9$ as $u_i$ appears in at most three clauses. Each vertex in a clause gadget has three edges inside the cube, and at most three edges to truth-setting gadgets, and thus has degree at most $6$.

        Now let us assume that $\varphi$ is a shift of $G$. Let $T_{i}$ be a truth-setting gadget. We claim that the image of $T_{i}$ under $\varphi$ is $T_{i}$. To see this, we first observe that $x_{i},y_{i},\ell_{1}^{i},\ell_{2}^{i}$ have neighbors only in $T_{i}$. Each of the vertices $\{ u_i(0), u'_i(0), u_i(1), u'_i(1) \}$
        must map to a neighbour of $x_i$ or $y_i$, i.e., a vertex in $T_i$. Indeed $\varphi$ restricted to $T_i$ is one of the two maps identified in \Cref{claim:shift}.
        
        With that a vertex in a clause gadget must map to a vertex in a clause gadget.  Since there are no edges between clause gadgets, this forces the image of $Q_{3}^{c_{\ell}}$ to be itself under $\varphi$.
    \end{proof}

    Given a vertex $abc$ of $Q_3$, we let $a'bc$ be its neighbour corresponding to the negation of the first coordinate, i.e., $a' = 1 -a$.  The map $\varphi(abc)=a'bc$ is a shift automorphism of $Q_3$ of order $2$. Clearly, similar maps exist for the second and third coordinates.  We call such shift automorphisms \emph{matching induced}.
    We note there are other shift automorphisms of $Q_3$ obtained by rotation of the cube. In fact, these order $4$ maps are the only other shift automorphisms.
    
    \begin{claim}\label{claim:shiftimpliessat}
        Let $\varphi$ be a shift automorphism of $G$ and let $c_\ell=\{u_1, u_2, u_3 \}$ be a clause of $G$. Then $\varphi$ restricted to a clause gadget $Q_3^{c_\ell}$ is matching induced.  Moreover, if the matching is induced on coordinate $i$, then $\varphi$ corresponds to setting $u_i$ TRUE and the other two literals FALSE.
    \end{claim}

    \begin{proof}
        First observe by \Cref{claim:images} that (the restriction of) $\varphi$ is a shift automorphism of $Q_{3}^{c_{\ell}}$ to itself. Suppose to the contrary that $\varphi$ is not matching induced. Without loss of generality, assume $\varphi(000)=100$ and $\varphi(100)=110$. Further assume the clause $c_\ell$ has literals $u_1, u_2, u_3$ as in \Cref{fig:clause}. Consider the edges to $T_1$, namely $(000)u_1(0), (100)u_1(1), (110)u'_1(1)$. In follows $\varphi(u_1(0))=u_1(1)$ and $\varphi(u_1(1))=u'_1(1)$, contrary to \Cref{claim:shift}. By symmetry, any shift-automorphism of $G$ must be matching induced on each clause gadget.

        Thus, assume again without loss of generality that $\varphi$ is induced on coordinate $1$. As above $\varphi(000)=100$ implies $\varphi(u_1(0))=u_1(1)$.  Where as the edges $(000)u_2(0)$ and $(100)u'_2(0)$ imply $\varphi(u_2(0))=u'_2(0)$ and similarly $\varphi(u_3(0))=u'_3(0)$.  Thus, $\varphi$ corresponds to setting $u_1$ to TRUE and $u_2, u_3$ to FALSE.
        \end{proof}

    \begin{claim}
        The graph $G$ has a shift automorphism if and only if $\Phi$ is a YES-instance.
    \end{claim} 

    \begin{proof}
    By  \Cref{claim:shiftimpliessat}, if $G$ admits a shift automorphism $\varphi$, then the restriction of $\varphi$ to each clause gadget corresponds to setting exactly one literal true.

    Conversely, if $\Phi$ is a satisfying truth assignment that for some clause $c_\ell = \{ u_i, u_j, u_k \}$ set $u_i$ true and $u_j, u_k$ false, then the assignments in \Cref{claim:images} define maps on $T_i, T_j, T_k$ that extend to a shift automorphism on $Q_3^{c_\ell}$ induced by the first coordinate.  Similar arguments hold for the case that $u_j$ or $u_k$ is the unique true literal in $c_\ell$.
    \end{proof}

This series of claims proves the theorem.

\section{Subcubic graphs}
\label{sec:cubic}

In this section, we show that a subcubic graph admits shift automorphisms if and only if it is a cycle, a ladder, a prism or a M\"obius ladder. This characterization has two consequences: First, the problem \textsc{Shift Automorphism} on subcubic graphs admits a polynomial-time algorithm and second, that a subcubic graph that is a core is hom-idempotent if and only if it is isomorphic to an odd cycle or a non-bipartite M\"obius ladder.
We first prove a technical lemma that gives a lower bound on the number of edges between two adjacent orbits of a shift automorphism.

\begin{lemma}
    \label{lem:twoorbits}
    Let $G$ be a graph and $\sigma$ be a shift of $G$. Furthermore, let $C_1$, $C_2$ be two orbits of $\sigma$ of length $r$ and $s$, respectively. If $G$ has an edge between $C_1$ and $C_2$, then each vertex of $C_1$ has at least $\lcm(r, s) / r$ neighbors in $C_2$.
\end{lemma}
\begin{proof}
    Let $C_1 = u_0, u_1, \ldots, u_{r-1}$ and $C_2 = v_0, v_1, \ldots, v_{s-1}$ and assume without loss of generality that $e = \{u_0, v_0\}$ is an edge of $G$. We have $u_0 = \sigma^{ir}(u_0)$ for $i \geq 0$, so $u_0 \in \sigma^{ir}(e)$ for any $i \geq 0$. Furthermore, $\ell = \lcm(r, s)$ is the smallest positive integer, such that $e = \sigma^{\ell}(e)$. Using the other end of $e$, the vertices $\{ \sigma^{ir}(v_0) \mid 0 \leq i < \ell/r \}$ are distinct, so $u_0$ has at least $\lcm(r, s)/r$ different neighbors in $C_2$. The same holds for any other vertex by renaming vertices and applying the same reasoning.
\end{proof}

\begin{lemma}
    \label{lem:cubic:shift}
    Let $G$ be a connected subcubic graph. Then $G$ admits a shift automorphism if and only if $G$ is isomorphic to a cycle, a ladder, a prism, or a M\"obius ladder.
\end{lemma}
\begin{proof}
    Let $\sigma : G \to G$ be a shift automorphism of $G$. First, suppose that
    $\sigma$ has a single orbit and recall that, since $\sigma$ is an
    automorphism, it maps any vertex $v$ to $G$ to a vertex $\sigma(v)$ of the
    same degree. The orbit of $\sigma$ corresponds to a Hamilton cycle $C$ of
    $G$. Since $G$ is subcubic, either $G$ is 2-regular or 3-regular. If $G$ is
    2-regular, then it is isomorphic to a cycle. Otherwise, $G$ is 3-regular
    and $M := E(G) - E(C)$ is a perfect matching of $G$. Let $v \in (G)$.
    Furthermore, let $w = \sigma(v)$ and let $v'$ (resp., $w'$) be the vertex
    matched to $v$ (resp., $w$) by $M$. Then $w' = \sigma(v')$, since otherwise
    the edge $vv'$ is mapped to a non-edge by $\sigma$. Since the reasoning
    holds for any $v \in V(G)$, we have that $G$ is isomorphic to a M\"obius
    ladder. 

    We now consider the case that $\sigma$ has $\ell = 2$ orbits $C_1$ and
    $C_2$, say of size $r$ and $s$, respectively. Without loss of generality,
    we may assume that $r \leq s$. Since $G$, is connected, there is at least
    one edge $e = \{u, v\}$ between $C_1$ and $C_2$. By \cref{lem:twoorbits},
    each vertex of $C_1$ is connected to $\lcm(r, s)/r$ vertices of $C_2$ and
    to at most two neighbors in the same orbit. 
    If $r=2$, then $s \in \{2, 4\}$, since $G$ is subcubic. If $s=2$, then $G$
    is either $C_4$ or $K_4 \cong M_2$.  If $s = 4$ then $G$ is $K_{3, 3} \cong
    M_3$. Assume now that $r \geq 3$. 
    Since $r, s \geq 3$ and $G$ is subcubic, each vertex in of $C_1$ has at
    most one neighbor in $C_2$. Since $G$ is connected, we conclude that $r = s
    = |V|/2$, so each vertex of $C_1$ has exactly one neighbor in $C_2$. Then
    $\{\sigma^i(e)\}_{0 \leq i < r=s}$ is a perfect matching of consecutive
    vertices on $C_1$ and $C_2$, respectively, so $G$ is isomorphic to a prism.

    Now suppose that $\sigma$ has $\ell \geq 3$ orbits $C_1, C_2, \ldots,
    C_\ell$. Since $G$ is connected, there exist three orbits $C_i, C_j, C_k$,
    such that there is at least one edge between $C_i$ and $C_j$ and at least
    one edge between $C_j$ and $C_k$. By \cref{lem:twoorbits}, each vertex of
    $C_j$ is adjacent to $C_i$ and $C_k$. If $C_j$ is a cycle, then we have a
    contradiction with $G$ being subcubic, so $C_j$ has length two. Furthermore,
    any vertex of $C_j$ is adjacent to $\lceil |C_i|/2 \rceil$ vertices of
    $C_i$, so $C_i$ has length two; and the same holds for $C_k$. Therefore,
    $C_i$, $C_j$ and $C_k$ all have length two. By applying this reasoning
    inductively, we conclude that $C_1, C_2, \ldots, C_\ell$ all have length
    two.  It follows that $C_1, C_2, \ldots, C_\ell$ forms a perfect matching
    $M$ of $G$. 
    Then $G - M$ is a disjoint union of paths and cycles $K_1, K_2, \ldots,
    K_t$.  If $M$ contains an edge that connects two different paths or cycles
    $K_i$ and $K_j$, then $\sigma(K_i) \subseteq K_j$, since all edges of $K_i$
    are mapped by $\sigma$ to edges of $K_j$ and $M$ is a perfect matching.
    Since the same reasoning holds when exchanging $K_i$ and $K_j$, we have
    that $K_i \cong \sigma(K_j)$.  Since $G$ is subcubic and connected, we
    conclude that $K_i$ and $K_j$ are the only connected components of $G - M$,
    so $t=2$. 
    If $K_i$ and $K_j$ are cycles, then $G$ is isomorphic to a prism. Otherwise, $K_i$ and $K_j$ are paths of the same length, so $G$ is a ladder.
    If $M$ contains only edges within each of the cycles $K_1, K_2, \ldots, K_t$, then $t=1$, since $G$ is connected. Let $v_i$ and $v_{i+1}$ be two consecutive vertices of the cycle $K_1 = v_0, v_1, \ldots, v_{n-1}$, where $n = |V(G)|$ and the indices are taken modulo $n$, and let $v_i' = \sigma(v_i)$ and $v'_{i+1} = \sigma(v_{i+1})$. Then $v'_i v'_{i+1}$ is an edge of $K_1$. Since this holds for any $1 \leq i \leq n$, we have that $G$ is isomorphic to a Möbius ladder.
\end{proof}

Since the graph isomorphism problem is polynomial on bounded-degree graphs~\cite{L:82}, we may check in polynomial time whether a give subcubic graph is one of the graphs from \Cref{lem:cubic:shift}. Together with \Cref{lem:cubic:shift}, this implies the following algorithmic result.

\begin{theorem}
    \textsc{Shift Automorphism} on subcubic graphs admits a polynomial-time algorithm.
\end{theorem}

We now show that the subcubic graphs that are cores and hom-idempotent are precisely the M\"obius ladders $M_n$ for odd $n$. For a graph $G$, we denote by $S_G$ the set of shift automorphisms of $G$.
By the following characterization of hom-idempotent graphs from~\cite{LLT:98}, in order to determine the subcubic cores that are hom-idempotent, it suffices to consider subcubic cores that admit shifts.

\begin{proposition}[{\cite[Proposition 2.3]{LLT:98}}]
    \label{prop:hom:cay}
    A graph $G$ is hom-idempotent if and only if $G \leftrightarrow \mathrm{Cay}(\Aut(G^\bullet, S_{G^\bullet}))$.
\end{proposition}

Furthermore, we will need the following lemma, which establishes in particular that for even $n$, the M\"obius ladder $M_n$ is a core. We suspect that this has been proved elsewhere, but we could not find a reference.

\begin{lemma}
    \label{lemma:moebius}
	Let $n \geq 2$. The M\"obius ladder $M_n$ on $2n$ vertices is a core if $n$ is odd and its core is $K_2$ otherwise.
\end{lemma}
\begin{proof}
    First, let $n \geq 2$ be even. Then $M_n$ is bipartite, so $(M_n)^\bullet \cong K_2$, so we have that $M_n$ is not a core.
    Now let $n$ be odd. Notice that the odd girth of $M_n$ is $n+1$. Moreover, any two vertices of $M_n$ belong to an odd cycle of length $n+1$. If $M_n$ is not a core, then there is map $\phi:M_n \to M$ where $M$ is a proper subgraph of $M_n$.  In particular, $\phi(v_i)=\phi(v_j)$ for some $i \neq j$. But then the image of the common $n+1$ cycle to which $v_i$ and $v_j$ belong includes a shorter odd cycle, a contradiction to $M$ being a subgraph of $M_n$.

\end{proof}

\begin{theorem}
    \label{thm:cubic:hom}
    Let $G$ be a subcubic graph that is a core. Then $G$ is hom-idempotent if and only if $G$ is isomorphic to $C_n$ or $M_n$ for some odd $n \geq 2$.
\end{theorem}
\begin{proof}
    Notice that having a shift is a necessary condition for a core to be hom-idempotent (see \Cref{prop:hom:cay}), so it suffices to consider the subcubic graphs from \Cref{lem:cubic:shift} that are cores.
    First, let $G$ be the $\ell$-prism $L_\ell$. If $\ell$ is even then $G$ is bipartite, so it is not a core. If $\ell$ is odd then we obtain a homomorphism $G \to C_\ell$ by mapping $u_i$ to $v_{i+1 \pmod \ell}$ for $0 \leq i < \ell$, so $G$ is not a core. If $G$ is isomorphic to either a ladder or an even cycle, then it is not a core. Since odd cycles are cores, it remains to consider the case where $G$ is a M\"obius ladder $M_n$. We conclude from \Cref{lemma:moebius} that $G$ is a core if and only if $n \geq 2$ is odd.
\end{proof}

\section{Planar graphs}
\label{sec:planar}

In this section, we characterize all planar graphs that admit a shift automorphism. Based on this characterization, we obtain a polynomial-time algorithm for \textsc{Shift Automorphism} on planar graphs. 
The characterization of planar graphs that admit a shift automorphism is the following.

\begin{theorem}
    \label{thm:planar}
    A connected planar graph $G$ on $n$ vertices admits a shift automorphism if and only if at least one of the following holds.
    \begin{enumerate}
        \item For some $1 \leq \ell < n/2$, the graph $G$ admits a vertex partition into $\ell$ induced cycles $C_1, C_2, \ldots, C_\ell$ of the same length $k \geq 3$, such that for all $1 \leq i < j \leq \ell$, we have that $G[C_i \cup C_j]$ is isomorphic to
        \begin{enumerate}
            \item the disjoint union of two $k$-cycles if $j> i+1$, and 
            \item either the $k$-prism or the $k$-prism with diagonals if $j = i + 1$.
	\end{enumerate} \label{itm:planar:dinter}
        \item The vertex set of $G$ admits a partition into sets $A$ and $B$, such that $G[A]$ and $G[B]$ are outerplanar
		and there exists a graph isomorphism $\sigma : G[A] \to G[B]$, such that for any edge $uv$ of $G[A]$, if $uv$ is adjacent only to the unbounded face of $G[A]$ then $G[u, v, \sigma(v), \sigma(u)]$ is isomorphic to $C_4$ or $K_4$ and  otherwise, $G[u, v, \sigma(v), \sigma(u)]$ is isomorphic to $C_4$. \label{itm:planar:dn2}
    \end{enumerate}
\end{theorem}
Notice that \Cref{itm:planar:dn2} of \Cref{thm:planar} is related to the task of edge- or vertex-partitioning a planar graph into outerplanar graphs, see~\cite{Goncalves:05,KU:24,Thomassen:95}. 
A key insight in the proof of \Cref{thm:planar} is that if a planar graph admits a shift automorphism, then all orbits have the same length. This allows us to consider \emph{the} orbit length as a parameter of a shift automorphism.

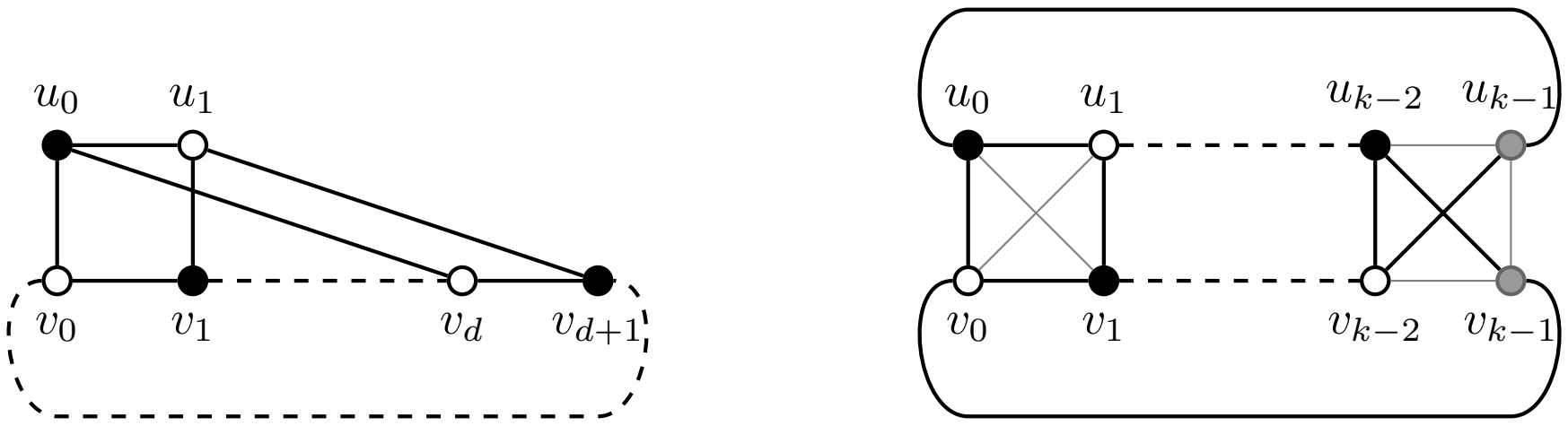
\begin{figure}
	\begin{center}
		\begin{subfigure}[t]{0.4\linewidth}
			\centering\begin{tikzpicture}
				\node[blackvertex,label=above:$u_0$] (u0) {};
				\node[whitevertex,label=above:$u_1$,right of=u0] (u1) {};

				\node[whitevertex,label=below:$v_0$,below of=u0] (v0) {};
				\node[blackvertex,label=below:$v_1$,right of=v0] (v1) {};
				\node[whitevertex,label=below:$v_d$,right=5em of v1] (v2) {};
				\node[blackvertex,label=below:$v_{d+1}$,right of=v2] (v3) {};
				\node[below of=v0]  (z1) {};
				\node[below of=v3]  (z2) {};

				\draw[thick] (u1) -- (u0) -- (v0) -- (v1) -- (u1);
				\draw[thick] (v2) -- (v3);
				\draw[thick] (u0) -- (v2);
				\draw[thick] (u1) -- (v3);

				\draw[thick,dashed] (v1) -- (v2);
				\draw[thick,dashed] (v0) to[out=180,in=180] (z1.center) to (z2.center) to[out=0,in=0] (v3);
			\end{tikzpicture}
			\caption{$u_0$ has a neighbor $v_d$ with $d \not\in \{ \pm 1 \}$. \label{fig:o2:differentlength}}
		\end{subfigure}
		\begin{subfigure}[t]{0.4\linewidth}
			\centering\begin{tikzpicture}
				\node[blackvertex,label=above:$u_0$] (u0) {};
				\node[whitevertex,label=above:$u_1$,right of=u0] (u1) {};
				\node[right of=u1]	(u2) {}; 
				\node[blackvertex,label=above:$u_{k-2}$,right of=u2]	(u3) {};
				\node[grayvertex,label=above:$u_{k-1}$,right of=u3]	(u4) {};

				\node[whitevertex,label=below:$v_0$,below of=u0] (v0) {};
				\node[blackvertex,label=below:$v_1$,right of=v0] (v1) {};
				\node[right of=v1]	(v2) {}; 
				\node[whitevertex,label=below:$v_{k-2}$,right of=v2]	(v3) {};
				\node[grayvertex,label=below:$v_{k-1}$,right of=v3]	(v4) {};

				\node[above of=u0] (z1) {};
				\node[above of=u4] (z2) {};
				\node[below of=v0] (w1) {};
				\node[below of=v4] (w2) {};

				\draw[thick] (u1) -- (u0) -- (v0) -- (v1) -- (u1);
				\draw[gray] (u3) -- (u4) -- (v4) -- (v3);
                \draw[thick] (v3) -- (u3);
				\draw[gray] (u0) -- (v1) (u1) -- (v0);
				\draw[thick] (u3) -- (v4) (u4) -- (v3);

				\draw[thick,dashed] (u1) -- (u3) (v1) -- (v3);

				\draw[thick] (u0) to[out=180,in=180] (z1.center) to (z2.center) to[out=0,in=0] (u4);
				\draw[thick] (v0) to[out=180,in=180] (w1.center) to (w2.center) to[out=0,in=0] (v4);
			\end{tikzpicture}
			\caption{$u_0$ is a adjacent to both $v_1$ and $v_{-1}$.\label{fig:o2:samelength}}
		\end{subfigure}
	\end{center}
	\caption{$K_{3,3}$-minors in the case of two orbits. Black and white vertices indicate the bipartition. Gray vertices are internal to paths joining black and white vertices. Dashed edges correspond to paths.\label{fig:o2:k33}}
	\label{fig:K33}
\end{figure}

\begin{lemma}
    \label{lem:planar:samelength}
    Let $G$ be a connected planar graph and $\sigma$ be a shift automorphism of $G$. Then all orbits of $\sigma$ have the same length.
\end{lemma}
\begin{proof}
    Suppose to the contrary $G$ has a shift automorphism $\sigma$ with two distinct orbits $u_0, u_1, \dots, u_{k-1}$ and $v_0, v_1, \dots, v_{\ell-1}$ of different lengths $k \neq \ell$. Since $G$ is connected, we may assume that $u_0$ and $v_0$ that are adjacent. Furthermore, without loss of generality, we assume that $2 \leq k < \ell$.
    
    Let $d = \gcd(k, \ell)$. By B\'ezout's identity, there are integers $a, b \in \mathbb{Z}$, such that $d=ak - b\ell$ (or $d+b\ell = ak$). 
    So $u_0 = \sigma^{jak}(u_0)$ and $v_{jd}=\sigma^{jak}(v_0)$ for $j=0,1,2,\dots$.  Similarly, $u_{jd}v_0$ is an edge for each $j$. 
Using the shift $\sigma$ we conclude $u_iv_j \in E(G)$ if $i \equiv j \pmod{d}$.

    First suppose $d=1$. Then, the subgraph induced by $\{ u_0, u_1, v_0, v_1, v_2 \}$ together with the path $v_2, v_3, \dots, v_0$ is a subdivision of $K_5$, a contradiction. Now suppose $d \geq 2$. Notice that since $k < \ell$ and $\gcd(k, \ell) = d$, we have that $\ell \geq k+d \geq 2d$. Then the vertices $u_0, u_1, v_0, v_1, v_{d}, v_{d+1}$ and the paths connecting them form a subdivision of $K_{3,3}$ as shown in \cref{fig:o2:differentlength}.
\end{proof}

We now characterize the connected planar graphs that admit shifts. Let $G$ be a connected planar graph on $n$ vertices. Due to \Cref{lem:planar:samelength}, we may distinguish several cases depending on the possible orbits sizes of a shift of $G$, treating the extreme cases of a single orbit of size $n$ and $n/2$ orbits of size $2$ first. Notice that $G$ admits a shift $\sigma$ with a single orbit of size $n$ if and only if the automorphism group of $G$ includes a cyclic group, so $G$ is a \emph{circulant graph}. Planar circulant graphs were characterized by Heuberger in~\cite{Heuberger:03}. According to his characterization, those planar circulant graphs admitting a shift with an orbit of size $n$ are precisely the $n$-cycle $C_n$ and, for even $n$, the graph $C_n^+$ on the vertex set $v_0, v_1, \ldots, v_{n-1}$ with edge-set
\[
	E(C_n^+) = \{ v_iv_j \mid 0 \leq i < n,\, j = i + a \pmod n,\, a \in \{1, 2\} \}\enspace,
\]
which is isomorphic to the $n/2$-prism with diagonals $DL_{n/2}$. Therefore, the graph $G$ admits a shift with an orbit of size $n$ if and only if it is isomorphic to $C_n$ or $C_n^+$. We summarize this result in the next lemma. 
\begin{lemma}
	Let $G$ be a planar graph. Then $G$ admits a shift automorphism with precisely one orbit if and only if $G$ is isomorphic to $C_n$, $n \geq 3$ or $C_{n}^+$, $n \geq 4$ ($n$ even).
	\label{lem:planar:circulant}
\end{lemma}

Notice that both $C_n$ and $C_n^+$ are contained in the graphs described in \Cref{itm:planar:dinter} of \Cref{thm:planar}.
Now consider the case that $\sigma$ has $n/2$ orbits, each of size $2$. We show, roughly, that in this case, the graph $G$ can be vertex-partitioned into two copies of an outerplanar graph $G'$, such that the endpoints of the two copies of an edge of $G'$ induce either a $C_4$ or a $K_4$, where a $K_4$ is only possible when the edge is adjacent only to the unbounded face of $G'$.

\begin{figure}
	\begin{center}
		\begin{subfigure}[t]{0.4\linewidth}
			\centering\begin{tikzpicture}
				\node[blackvertex] (u0) {};
				\node[blackvertex,below of=u0] (u1) {};
				\node[blackvertex,left of=u1] (u2) {};
				\node[blackvertex,right of=u1] (u3) {};
				\node[blackvertex,below of=u1] (u4) {};

				\draw[thick] (u0) -- (u2) -- (u4) -- (u3) -- (u0) -- (u1) -- (u4);

				\node[blackvertex,right=8em of u0] (v0) {};
				\node[blackvertex,below of=v0] (v1) {};
				\node[blackvertex,left of=v1] (v2) {};
				\node[blackvertex,right of=v1] (v3) {};
				\node[blackvertex,below of=v1] (v4) {};

				\draw[thick] (v0) -- (v2) -- (v4) -- (v3) -- (v0) -- (v1) -- (v4);

				\draw[thick,dashed] (u0) -- (v0);
				\draw[thick,dashed] (u3) -- (v2);
				\draw[thick,dashed] (u4) -- (v4);
				\draw[thick,dashed] (u1) to[bend left=25] (v1);

				\node[below=1em of u4] (z1) {};
				\node[below=1em of v4] (z2) {};
				\draw[thick,dashed] (u2) to[out=270,in=180] (z1.center) to (z2.center) to[out=0,in=270] (v3);
			\end{tikzpicture}
			\caption{\label{fig:outerplanar:k23}}
		\end{subfigure}
		\begin{subfigure}[t]{0.4\linewidth}
			\centering\begin{tikzpicture}[node distance=4em]
				\node[blackvertex] (u1) {};
				\node[blackvertex,below left of=u1] (u2) {};
				\node[blackvertex,below right of=u2] (u3) {};
				\node[blackvertex] (u4) at (barycentric cs:u1=0.5,u2=0.5,u3=0.5) {};

				\node[blackvertex,right=6em of u1] (v1) {};
				\node[blackvertex,below right of=v1] (v2) {};
				\node[blackvertex,below left of=v2] (v3) {};
				\node[blackvertex] (v4) at (barycentric cs:v1=0.5,v2=0.5,v3=0.5) {};

				\draw[thick] (u1) -- (u2) -- (u3) -- (u1) -- (u4) -- (u2) (u4) -- (u3);
				\draw[thick] (v1) -- (v2) -- (v3) -- (v1) -- (v4) -- (v2) (v4) -- (v3);

				\draw[thick,dashed] (u1) -- (v1) (u3) -- (v3) (u4) -- (v4);

				\node[below=1em of u3] (z1) {};
				\node[below=1em of v3] (z2) {};
				\draw[thick,dashed] (u2) to[out=270,in=180] (z1.center) to (z2.center) to[out=0,in=270] (v2);
			\end{tikzpicture}
			\caption{\label{fig:outerplanar:k5}}
		\end{subfigure}
	\end{center}
	\caption{Two minors of $G$ in the proof of \Cref{lem:outerplanar}. The edges that correspond to orbits of the shift $\sigma$ are indicated by the dashed edges.\label{fig:outerplanar}}
\end{figure}
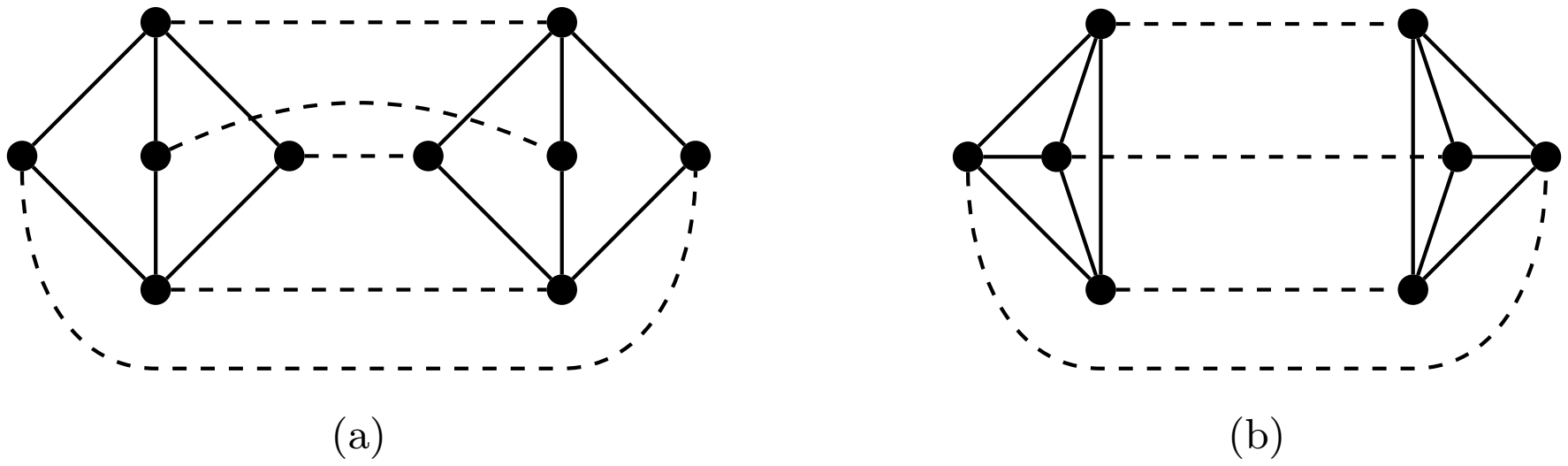

\begin{lemma}
	\label{lem:outerplanar}
	Let $G$ be a connected planar graph on an even number $n$ of vertices. Then $G$ admits a shift automorphism with $n/2$ orbits (each of size 2) if and only if $G$ admits an automorphism $\sigma$ such that the following hold.
	\begin{enumerate}
		\item The vertex set of $G$ can be
	partitioned into sets $A$ and $B$, such that $G[A]$ and $G[B]$ are
	outerplanar with $\sigma(A) = B$, and \label{itm:planar:partition}
		\item for any edge $uv$ of $G[A]$, if $uv$ is adjacent only to the unbounded face of $G[A]$ then $G[u, v, \sigma(v), \sigma(u)]$ is isomorphic to $C_4$ or $K_4$ and  otherwise, $G[u, v, \sigma(v), \sigma(u)]$ is isomorphic to $C_4$. \label{itm:planar:composition}
	\end{enumerate}
\end{lemma}
\begin{proof}
	We first prove the necessity of condition \ref{itm:planar:partition} and for this purpose, given a shift $\sigma$ of $G$, we will construct the partition $V(G) = A \cup B$. Initially, $A$ and $B$ are empty. Let $u$ be any vertex of $G$ and put $u$ in $A$ and $\sigma(u)$ in $B$. Until each vertex of $G$ is either in $A$ or in $B$, repeatedly choose a vertex $v \notin A \cup B$ adjacent to a vertex $u \in A$. This is always possible since otherwise $G$ is not connected. 
    Put $v$ in $A$ and $\sigma(v)$ in $B$. This procedure is well-defined since $G$ is connected and the orbits of $\sigma$ form a perfect matching of $G$. Notice that throughout $|A| = |B|$ by construction and that $G[A] \simeq G[B]$ since $\sigma$ is an automorphism.

	We show that that $G[A]$ (and hence $G[B]$) is outerplanar. Recall a graph is outerplanar if and only if it contains neither $K_{2,3}$ or $K_4$ as a minor. Assume for a contradiction that $G[A]$ contains a $K_{2, 3}$-minor. Then $\sigma$ maps it to a $K_{2,3}$-minor of $G[B]$. Since $\sigma$ is a shift automorphism, $u\sigma(u)$ is an edge of $G$ for any vertex $u$ of $G$. We conclude that the graph shown in \cref{fig:outerplanar:k23} is a minor of $G$. However, $K_{3,3}$ is a minor of this graph, which contradicts the planarity of $G$. Now suppose $G[A]$ contains a $K_4$-minor. Similarly to the previous case, it is mapped by $\sigma$ to a $K_4$-minor of $G[B]$. We conclude that the graph shown in \cref{fig:outerplanar:k5} is a minor of $G$. However, this graph contains $K_{5}$ as a minor, which contradicts the planarity of $G$. It follows that $G[A]$ is outerplanar.

	To prove the necessity of condition \ref{itm:planar:composition}, consider an edge $uv$ of $G[A]$. Assume that the edge $uv$ is incident to a bounded face of $G[A]$ and assume for a contradiction that $G[u, v, \sigma(v), \sigma(u)] \simeq K_4$. Then the following graph is a minor of $G$.
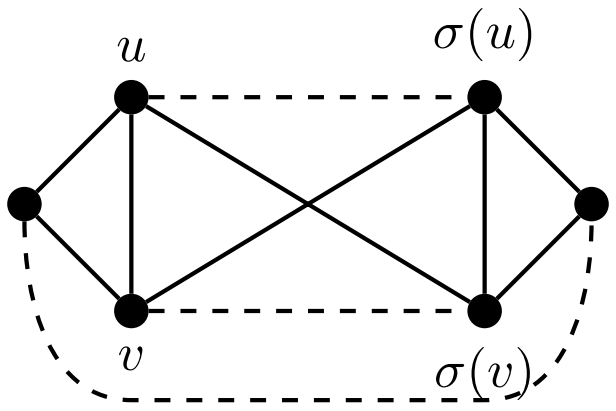
	\begin{center}
			\centering\begin{tikzpicture}
				\node[blackvertex,label=above:$u$] (u1) {};
				\node[blackvertex,below left of=u1] (u2) {};
				\node[blackvertex,below right of=u2,label=below:$v$] (u3) {};

				\node[blackvertex,right=6em of u1, label=above:$\sigma(u)$] (v1) {};
				\node[blackvertex,below right of=v1] (v2) {};
				\node[blackvertex,below left of=v2, label=below:$\sigma(v)$] (v3) {};

				\draw[thick] (u1) -- (u2) -- (u3) -- (u1);
				\draw[thick] (v1) -- (v2) -- (v3) -- (v1);
				\draw[thick] (u1) -- (v3) (u3) -- (v1);

				\draw[thick,dashed] (u1) -- (v1) (u3) -- (v3) ;

				\node[below=1em of u3] (z1) {};
				\node[below=1em of v3] (z2) {};
				\draw[thick,dashed] (u2) to[out=270,in=180] (z1.center) to (z2.center) to[out=0,in=270] (v2);
			\end{tikzpicture}
	\end{center}
	The dashed edges correspond to orbits of $\sigma$. Notice that this graph contains $K_{3,3}$ as a minor, which contradicts the planarity of $G$. Notice that $G$ contains either none or both of the edges $u\sigma(v)$ and $v\sigma(u)$, so whenever $uv$ is adjacent to a bounded face of $G[A]$, we have that $G[u, v, \sigma(v), \sigma(u)] \simeq C_4$. If $uv$ is adjacent only to the unbounded face of $G[A]$, we may draw $u\sigma(v)$ without crossing and, by following the outer face of $G$ from $v$ to $\sigma(u)$, we may draw the edge $v\sigma(u)$ without crossing.

	We now prove that conditions \ref{itm:planar:partition} and \ref{itm:planar:composition} are sufficient. Assume that they are satisfied and let $A, B$ be a corresponding partition of $V$. Due to condition \ref{itm:planar:partition}, the automorphism $\sigma$ maps each vertex $v \in A$ to $\sigma(v) \in B$ and, by condition \ref{itm:planar:composition}, we have that $v$ and $\sigma(v)$ are neighbors in $G$. Therefore, $\sigma$ is a shift.
\end{proof}

In the following, we treat the remaining case of shifts having orbits of size between 3 and $n-1$.

\begin{lemma}
	Let $G$ be a planar graph that admits a shift $\sigma$ and let $C_1$ and $C_2$ be two orbits of $\sigma$ of size at least three that are connected by at least one edge. .
	Then $G[C_1 \cup C_2]$ is isomorphic to either a prism or a prism with diagonals.
	\label{lem:samelength}
\end{lemma}
\begin{proof}
	By \cref{lem:planar:samelength}, the orbits $C_1$ and $C_2$ have the same length $k \geq 3$, say on vertices $u_0, u_1, \ldots, u_{k-1}$ (respectively $v_0, v_1, \ldots, v_{k-1}$) where $\sigma(u_i) = u_{i+1}$ (respectively $\sigma(v_i) = v_{i+1}$), where index arithmetic is modulo $k$.  By assumption, there exists an edge between the two orbits $C_1$ and $C_2$ and we may assume without loss of generality that $u_iv_i$ is an edge of $G$ for each $0 \leq i < k$. Finally, by~\cite{Heuberger:03} each of $C_1$ and $C_2$ is either a cycle or a circulant as described above.  However, it is straightforward to construct a subdivision of $K_{3,3}$ in $G[C_1 \cup C_2]$ if either is a circulant with connection set $\{ \pm 1, \pm 2 \}$.  Thus, both $C_1$ and $C_2$ induce a cycle.
    
	If $k = 3$, then the triangular prism is a subgraph of $G$. Additional edges between $C_1$ and $C_2$ may be present. If this is the case, without loss of generality, we may assume that there are edges $u_0v_1$, $v_1u_2$ and $u_2v_0$. Since $G$ admits a shift, the presence of any additional edges $C_1$ and $C_2$ implies that there will be the edges $u_0v_2$, $u_1v_0$ and $u_2v_1$, in which case the bipartite subgraph induced by $\{u_1, u_2, u_3\}$ and $\{v_1, v_2, v_3\}$ is a $K_{3,3}$, which contradicts the planarity of $G$. Therefore, the graphs $L_3$ and $DL_3$ shown in \cref{fig:prism3} are the only two planar graphs that admit shifts with two orbits, each of length 3.

	It remains to consider $k \geq 4$. If the only neighbour of $u_0$ in $C_2$ is $v_0$, then $G[C_1 \cup C_2]$ is a prism. Thus, assume $u_0$ has a neighbor $v_d$ were $d \neq 0$. First assume that $2 \leq d \leq k-2$. Now $G[C_1 \cup C_2]$ contains a $K_{3,3}$-minor as shown in \cref{fig:o2:differentlength}. By the planarity of $G$, we have $d \in \{ \pm 1\}$. If $u_0$ has both $v_1$ and $v_{k-1}$ as neighbors, then $G[C_1 \cup C_2]$ also contains a $K_{3,3}$-minor, see \cref{fig:o2:samelength}. This leaves by symmetry $u_0$ is adjacent to only $v_0$ and $v_1$ in $C_2$. Now $G[C_1 \cup C_2]$ is a prism with diagonals.
\end{proof}

\begin{figure}
    \begin{subfigure}[t]{0.45\linewidth}
    \centering\begin{tikzpicture}
				\node[blackvertex,label=below:$z_0$] (z1) {};
				\node[blackvertex,label=above right:$z_1$,above right of=z1] (z2) {};
				\node[blackvertex,label=below:$z_{k-1}$,below right of=z2] (z3) {};
                \node[whitevertex,label=above:$u_0$,left=3em of z1] (u1) {};
                \node[grayvertex,label=left:$u_1$,above left of=u1] (u2) {};
                \node[grayvertex,label=left:$u_{k-1}$,below left of=u1] (u3) {};

                \node[whitevertex,label=above:$v_{k-1}$,right=3em of z3] (v3) {};
                \node[grayvertex,label=right:$v_1$,above right of=v3] (v2) {};
                \node[grayvertex,label=right:$v_0$,below right of=v3] (v1) {};

                \node[whitevertex,label=right:$w_1$,above=3em of z2] (w2) {};
                \node[grayvertex,label=left:$w_0$,above left of=w2] (w1) {};
                \node[grayvertex,label=right:$w_{k-1}$,above right of=w2] (w3) {};
                
                \draw[thick] (z3) -- (z1) -- (z2);
                \draw[thick,dashed] (z3)-- (z2);
                \draw[thick] (u3) -- (u1) -- (u2);
                \draw[thick,dashed] (u3)-- (u2);
                \draw[thick] (v3) -- (v1) -- (v2);
                \draw[thick,dashed] (v3)-- (v2);
                \draw[thick] (w3) -- (w1) -- (w2);
                \draw[thick,dashed] (w3) -- (w2);

                \foreach \i in {1, 2, 3} {
                    \draw[thick] (z\i) -- (w\i);
                }
                \draw[thick] (u1) -- (z1) (u2) -- (z2);
                \draw[thick] (v2) -- (z2) (v3) -- (z3);
                \draw[thick] (u3) to[out=0,in=210]  (z3);
                \draw[thick] (v1) to[out=180,in=330]  (z1);
    \end{tikzpicture}
        \caption{An orbit on the vertices $z_0, z_1, \dots, z_{k-1}$ that is adjacent to three other orbits.}
        \label{fig:planar:star} 
    \end{subfigure}
    \hspace{1em}
    \begin{subfigure}[t]{0.45\linewidth}
        \centering\begin{tikzpicture}
            \node[grayvertex,label=above:$u_0$] (u1) {};
            \node[grayvertex,label=above:$u_1$,above left of=u1] (u2) {};
            \node[whitevertex,label=below:$u_{k-1}$,below left of=u1] (u3) {};
    
            \node[whitevertex,label=above:$v_0$,right=6em of u1] (v1) {};
            \node[blackvertex,label=above:$v_1$,above left of=v1] (v2) {};
            \node[blackvertex,label=below:$v_{k-1}$,below left of=v1] (v3) {};
    
            \node[blackvertex,label=above:$w_0$,right=6em of v1] (w1) {};
            \node[whitevertex,label=above:$w_1$,above left of=w1] (w2) {};
            \node[grayvertex,label=below:$w_{k-1}$,below left of=w1] (w3) {};
    
            \node[above of=w2] (ww2) {};
            \node[below of=w3] (ww3) {};
            \node[above of=u2] (uu2) {};
            \node[below of=u3] (uu3) {};
    
            \draw[thick,dashed] (u2) to[out=180,in=180] (uu2.center) to (ww2.center) to[out=0,in=0] (w2);
            \draw[thick,dashed] (u3) to[out=180,in=180] (uu3.center) to (ww3.center) to[out=0,in=0] (w3);
            \draw[thick,dashed] (u1) to[bend right=15] (w1);
            
            \draw[thick] (u2) -- (u1) -- (u3);
            \draw[thick,dashed] (u3) -- (u2);
            \draw[thick] (v2) -- (v1) -- (v3);
            \draw[thick,dashed] (v3) -- (v2);
            \draw[thick] (w2) -- (w1) -- (w3);
            \draw[thick,dashed] (w3) -- (w2);
            
            \foreach \i in {1, 2, 3} {
                \draw[thick] (u\i) -- (v\i);   
                \draw[thick] (v\i) -- (w\i);
            }
        \end{tikzpicture}
        \caption{Three orbits, in a collection of orbits with each connected to two other orbits.}
        \label{fig:planar:cycle}
    \end{subfigure}
    \caption{Two impossible orbit configurations for shifts of planar graphs. Black and white vertices indicate the bipartition. Gray vertices are internal to paths joining black and white vertices. Dashed edges correspond to paths.}
\end{figure}

\begin{lemma}
    \label{lem:planar:star}
    Let $G$ be a planar graph, let $\sigma$ be a shift of $G$ and let $C$ be an orbit of $\sigma$ of length $k \geq 3$. Then $C$ is adjacent to at most two other orbits of $\sigma$.
\end{lemma}
\begin{proof}
    Assume for a contradiction that $C$ is adjacent to three other orbits $C_i$, $1 \le i \le 3$. By \cref{lem:planar:samelength}, for $1 \leq i \leq 3$, the orbit $C_i$ has length $k$. The graph shown in \cref{fig:planar:star} is a subgraph of $G$.  By contracting the edges of the three orbits $C_1, C_2, C_3$ we see that the $G$ contains $K_{3,3}$ as a minor, a contradiction. 
\end{proof}

\begin{lemma}
    \label{lem:planar:cycle}
    Let $G$ be a connected planar graph that admits a shift $\sigma$ with at least two orbits of length at least three. Then there are two orbits of $\sigma$ that each have the property that they are adjacent to a single other orbit of $\sigma$.
\end{lemma}
\begin{proof}
    By \cref{lem:planar:samelength}, each orbit of $\sigma$ has the same length say $k \geq 3$.
    Assume for a contradiction that each orbit of $\sigma$ is adjacent to at least two other orbits. By \cref{lem:planar:star}, each orbit of $\sigma$ is adjacent to exactly two other orbits. Then, the graph in \cref{fig:planar:cycle} is a subgraph of $G$ containing a $K_{3,3}$ minor, a contradiction.
    Therefore, the graph obtained by contracting the orbits of $\sigma$ is a path.  Hence, there are two orbits that are adjacent to only a single other orbit.
\end{proof}

We now summarize the proof of \Cref{thm:planar}.
\begin{proof}[Proof of \Cref{thm:planar}]
	Let $G$ be a planar connected graph. Any shift of $G$ has $1 \leq d \leq n/2$ orbits. The characterization of all connected planar graphs with shifts having $d = 1$ and $d = n/2$ orbits are given in \Cref{lem:planar:circulant} and \Cref{lem:outerplanar}. Furthermore, if $G$ admits a shift with $1 < d <n/2$ orbits $C_1, C_2, \ldots, C_d$, then these orbits have the same length by \Cref{lem:planar:samelength} and contracting each orbit yields a path by \Cref{lem:samelength,lem:planar:star}, which implies condition \ref{itm:planar:dinter} of \Cref{thm:planar}. On the other hand, if $G$ admits a vertex partition into $k$ cycles $C_1, C_2, \ldots, C_k$ for some $1 < k < n/2$, each of length $\ell$, such that for $1 \leq i < j \leq \ell$, we have $G[C_i \cup C_j]$ is the disjoint union of two $\ell$-cycles if $j > i +1$ and either the $\ell$-prism or the $\ell$-prism with diagonals if $j = i+1$. We define $\sigma : V(G) \to V(G)$, by mapping each vertex of $C_i$ ($1 \leq i \leq k$) to the next vertex of the cycle (the direction has to be compatible). Then $\sigma$ is a shift automorphism.
\end{proof}

We now prove that \textsc{Shift Automorphism} on planar graphs admits a polynomial-time algorithm. The idea is to consider potential shift automorphisms by their orbit size and to provide a polynomial-time algorithm in each case. The most involved case is the one where each orbit has size two. We will treat it separately in \Cref{lem:planar:polytime:o2}. 

\begin{theorem}
	\textsc{Shift Automorphism} on planar graphs admits a polynomial-time algorithm.
	\label{thm:planar:polytime}
\end{theorem}

Let $G$ be a planar graph. Any shift automorphism $\sigma$ of $G$ where each orbit has size two defines a perfect matching $M \subseteq E(G)$ of $G$. That is, if $uv \in M$ then $\sigma(u) = v$ and $\sigma(v) = u$. The idea is to guess (by enumeration) one edge of $M$ and then to extend this matching to $M$ by propagation. We essentially show that any choice during the process yields a contradiction to the planarity of $G$, so if we correctly guess a single edge of $M$, the propagation procedure will yield a shift automorphism. If $G$ admits no such shift, at some point it will be impossible to extend the matching.

\begin{lemma}
	Let $G$ be a planar connected graph with an even number of vertices. Then there is a polynomial-time algorithm that finds a shift $\sigma$ of $G$ such that each orbit has size two or indicates correctly that $G$ admits no such shift.
	\label{lem:planar:polytime:o2}
\end{lemma}
\begin{proof}
	For each edge $e$ of $G$, we let $M = \{ e \}$ and extend it according to the following procedure. If at some point we conclude that $M$ cannot be extended to a perfect matching of $G$ that corresponds to a shift automorphism, we continue with the next edge of $G$. Let $M$ be the current matching and consider an edge $uv \in M$, such that both $u$ and $v$ have neighbors that are not covered by $M$ and $u$ and $v$ have the same degree. If this is not possible, then either $M$ is perfect or it cannot be extended to obtain a shift automorphism. If both $u$ and $v$ are of degree two, 
	let $N(u) = \{ v, x \}$ and $N(v) = \{u, y\}$. If $x$ and $y$ are adjacent, we add the edge $xy$ to $M$ and otherwise, $M$ cannot be extended to obtain a shift automorphism.
	Consider now the case that both $u$ and $v$ are of degree at least three. Let $x_1$ (resp., $y_1$) be a neighbor of $u$ (resp., $v$), such that $x_1$ and $y_1$ are adjacent and neither $x_1$ nor $y_1$ are covered by $M$. If such vertices do not exist, either we are done or $M$ cannot be extended to a perfect matching corresponding to a shift automorphism. We show that there is no other choice than adding $x_1y_1$ to $M$. Assume that $M + x_1y_1$ cannot be extended to a perfect matching that corresponds to a shift automorphism, but instead, there are vertices $x_1$ and $y_2$, such that $M + x_1y_2 + x_2y_1$ can. Then $u$ (resp., $v$) is adjacent to $x_2$ (resp., $y_2$) and $x_y$ must be adjacent to $y_2$. But then $G$ contains a $K_{3,3}$ subgraph, a contradiction. We may therefore test whether $M + x_1y_1$ is a shift automorphism on the vertices covered by $M$, $x_1$ and $y_1$. If so, we add $x_1y_1$ to $M$ and continue, otherwise we conclude that $M$ cannot be extended to a perfect matching that corresponds to a shift automorphism.

	Let $M$ be a perfect matching constructed by the above procedure. Then $\sigma(u) = v$ and $\sigma(v) = u$ for $uv \in M$ is a shift automorphism of $G$ by \Cref{lem:outerplanar}. If the above procedure fails to construct a perfect matching, then for any choice of the first edge, at some point the conditions of \Cref{lem:outerplanar} were not satisfied. Since there is no real choice when adding edges to $M$, we conclude that $G$ does not admit a shift where each orbit has size two.
\end{proof}

\begin{proof}[Proof of \Cref{thm:planar:polytime}]
	Let $G$ be a planar graph on $n$ vertices. If $G$ admits a shift automorphism, then we are in one of the two cases of \Cref{thm:planar}. We treat each case separately. In the first case, we have to test whether $G$ is isomorphic to $C_n$ or to $C_n^+$, which is clearly polynomial. If not, we treat the second case. We identify the orbits of a shift one by one, starting with the two orbits that are connected to only one other orbit, which exist by \Cref{lem:planar:cycle}. By \Cref{thm:planar}, they contain only vertices of degree 3 or 4, while the other orbits have vertices of degree 4, 5 and 6. If vertices of degree 3 are present, we may easily identify the corresponding orbits in the subgraph induced by those vertices, which is either a disjoint union of cycles or a prism. If the minimum degree of $G$ is four, consider an orbit $C$ that is adjacent to only one other orbit $C'$. Due to the minimum degree, we have that $G[C \cup C']$ is a $\ell$-prism with diagonals and therefore, the vertices of $C'$ are of degree 5 or 6 in $G$. Again, we may easily identify $C$ by testing for two adjacent vertices $u$ and $v$ of degree four if they have two neighbors $x$ and $y$ of degree 5, such that $\{u, v, x, y\}$ induces a diamond. This cannot be the case for degree-4 vertices of an orbit that is connected to two other orbits. As soon as an orbit adjacent to only one other orbit has been identified, we delete it and repeat until all orbits have been identified.
	If $G$ is not of this form, we are in the third case. First, if $G$ has an odd number of vertices, it admits no shift automorphism with orbits of size two. If $G$ has an even number of vertices, we apply \Cref{lem:planar:polytime:o2} to find in polynomial time such a shift automorphism if it exists. If in none of the three cases we identify a shift automorphism of $G$ then $G$ has no such automorphism at all. Each case is a test that runs in polynomial time, so the whole algorithm runs in polynomial time.
\end{proof}

In order to prove \Cref{thm:planar:homidempotent}, it will be convenient to show that the core of any non-bipartite outerplanar graph is an odd cycle. 

\begin{lemma}
	\label{lem:outerplanar:core}
	Let $G$ be an outerplanar graph of odd girth $g < \infty$. Then the core of $G$ is isomorphic to $C_g$.
\end{lemma}
\begin{proof}
	Observe that $C_g$ is the smallest odd cycle, such that $C_g \to G$, so it remains to show that $G$ admits a
	homomorphism to $C_g$. If $G$ has several connected components, we treat each one separately, so we may assume that $G$ is connected. We construct a homomorphism $f : G \to C_g$
	by traversing the weak dual $T$ of $G$. Recall that since $G$ is connected an outerplanar, we have that $T$ is a tree. For each $v \in
	V(T)$ we denote by $C_v$ the corresponding face of $G$. Pick any vertex $r$ of
	$T$ as root and define $f$ to be a partial homomorphism $G \to C_g$
	defined on $C_r$ by chosing any homomorphism $C_r \to C_g$. By the choice of $g$, at least one such homomorphism exists. We traverse
	$T$ in DFS or BFS order to extend $f$ inductively to a (total)
	homomorphism $G \to C_g$. Consider a vertex $v \in V(T)$ with parent $p$ at some
	point of the traversal and let  $X = V(C_v) \cap V(C_p)$. Since $G$ is
	outerplanar, we have that $|X| \leq 2$ and by the traversal order, the
	partial homomorphism $f$ is defined on $X$ and undefined on the remaining vertices of $C_v$. We extend $f$ to $C_v$, by
	choosing a homomorphism $C_v \to C_g$ that respects the precoloring on
	$X$ and continue the traversal of $T$. Finally, we obtain a
	homomorphism $f : G \to C_g$ as desired.
\end{proof}

From the above we obtain that any outerplanar graph is hom-idempotent. Notice that due to \Cref{lem:outerplanar:core}, we do not need to restrict ourselves to cores.
\begin{theorem}
	\label{thm:outhom}
	Let $G$ be an outerplanar graph. Then $G$ is hom-idempotent.
\end{theorem}
\begin{proof}
	Without loss of generality, we may assume that $G$ is connected. 
	If $G$ is edge-less, then clearly $G$ is hom-idempotent, so we may assume that $G$ contains at least one edge. If $G$ is bipartite, then $\mathrm{Cay}(\Aut(K_2),S_{K_2}) \cong K_2 \leftrightarrow G$, so by \Cref{prop:hom:cay}, $G$ is hom-idempotent. Otherwise, by \Cref{lem:outerplanar:core}, we have that $G \leftrightarrow C_g$, where $g < \infty$ is the odd girth of $G$, from which we obtain $\mathrm{Cay}(\Aut(C_g), S_{C_g}) \cong C_{g} \leftrightarrow G$, so again $G$ is hom-idempotent by \Cref{prop:hom:cay}.

\end{proof}

We now give a characterization of planar cores that are hom-idempotent.

\begin{theorem}
    \label{thm:planar:homidempotent}
	Let $G$ be a connected planar graph that is a core. Then $G$ is hom-idempotent if and only if $G$ is isomorphic to one of $\{K_1, K_2, C_{2k+1}, DL_{3k+1}, DL_{3k+2}\}$ for some $k \geq 1$.
\end{theorem}
\begin{proof}
    Notice that having a shift is a necessary condition for a core to be hom-idempotent (see \Cref{prop:hom:cay}), so it suffices to consider the graphs from \Cref{thm:planar} that are cores.
    Let $G$ be a graph from \Cref{itm:planar:dn2} of \Cref{thm:planar}. Then $G \cong  G' \square K_2$, where $G'$ is an outerplanar graph. If $G'$ is edge-less, then $G \cong K_2$, so it is a core. Otherwise, we have
    \[
	    G'^\bullet \to G' \square K_2 \to G'^\bullet \square K_2 \stackrel{\ref{lem:outerplanar:core}}{\to} G'^\bullet\enspace,
    \]
    where $G'^\bullet \cong K_2$ if $G'$ is bipartite and $G'^\bullet \cong C_g$ by \Cref{lem:outerplanar:core} otherwise, so $G$ is not a core. Therefore, the only graph from \Cref{itm:planar:dn2} 
    of \Cref{thm:planar} that is a core is $K_2$.

    Let $G$ be a graph from \Cref{itm:planar:dinter} of \Cref{thm:planar}. 
    \begin{claim}
    	$G^\bullet$ is isomorphic to one of $K_2$, $C_k$ and $DL_k$ for some $k \geq 3$.
    	\label{claim:saussage:core}
    \end{claim}
    \begin{proof}\claimproof
            If $G$ is bipartite, then $G^\bullet \cong K_2$. Otherwise, we show that $G^\bullet$ is isomorphic to a cycle or a prism with diagonals.
            Consider two consider two consecutive orbits $C_i$ and $C_{i+1}$ of $\sigma$ on the vertices $u_0, u_1, \ldots, u_a$ and $v_0, v_1, \ldots, v_a$, such that $G[C_i \cup C_{i+1}]$ is isomorphic to a prism. Then the mapping
            \[
                    f(v) = 
                    \begin{cases}
                            u_{i+1 \pmod a} &   \text{if $v = v_i$, and} \\
                            v               &   \text{otherwise.}
                    \end{cases}
            \]
            is a homomorphism $G \to G[C_1, C_2, \ldots, C_i, C_{i+2}, \ldots, C_\ell]$. If there are no two such consecutive orbits, we may similarly consider three consecutive orbits $C_i, C_{i+1}, C_{i+2}$ of $\sigma$ on the vertices $u_0, u_1, \ldots, u_a$, $v_0, v_1, \ldots, v_a$, and $w_0, w_1, \ldots, w_a$, respectively. If $G[C_i \cup C_{i+1}]$ and $G[C_{i+1} \cup C_{i+2}]$ are prisms with diagonals, assume without loss of generality, that $u_0v_1$ is an edge of $G$. If $v_0w_1$ (resp., $v_1w_0$) is an edge of $G$, then sending $w_i$ to $u_{i-2 \pmod a}$ (resp., $w_i$ to $v_i$) for $0 \leq i \leq a$ and mapping the remaining vertices to themselves is a homomorphism $G \to G[C_1, C_2, \ldots, C_i, C_{i+2}, \ldots, C_\ell]$. In each case, we eliminate one orbit of $\sigma$ from $G$ and by repeating these steps, we obtain either an odd cycle or a prism with diagonals.
    \end{proof}

    \begin{claim}
	    $DL_k$ is a core if $k$ is not a multiple of $3$ and its core is isomorphic to $K_3$ otherwise.
    \end{claim}
    \begin{proof}\claimproof
	    Recall that $DL_k$ is isomorphic to $C_{2k}^+$ and let $H \subseteq C_{2k}^+$ be the Hamilton cycle on the vertices $0, 1, \ldots, 2k$ of $C_{2k}^+$. If $k$ is a multiple of 3, then $DL_k$ is 3-colorable: consider a $1-2-3-1-2-3-\ldots$ coloring of the vertices of $H$ and observe that all triangles, and hence all edges of $C_{2k}^+$, are properly colored. Since $K_3 \to DL_k$, we have $DL_k^\bullet \cong K_3$.

	    Assume now that $k$ is not a multiple of 3 and let $K := (C_{2k}^+)^\bullet$. Since $C_{2k}^+$ is vertex transitive, so is $K$, and therefore, $K$ is $d$-regular for some $d \in \{2, 3, 4\}$. 
	    If $d = 2$, then $K \cong C_\ell$ for some $\ell \geq 3$. We have
	    \[
		    i(C_\ell) = \frac{\alpha(C_k)}{\ell} = \frac{\lfloor \ell/2 \rfloor}{\ell} \geq \frac{\ell-1}{2\ell} = \frac{1}{2} - \frac{1}{2\ell} \geq \frac{1}{3}
	    \]
	    Furthermore, $i(C_{2k}) = 1/3$ whenever $k$ is a multiple of 3 since we may chose exactly one vertex of each triangle and $i(C_{2k}) < 1/3$ otherwise. By the no homomorphism lemma, if $C_{2k}^+ \to C_{\ell}$, then $i(C_{2k}^+) \geq i(C_\ell)$, which does not hold. We conclude that $C_{2k}^+$ does not map to any cycle if $k$ is not a multiple of 3, so its core cannot be 2-regular.

	    Now consider the case that $K$ is 3-regular. Since $K$ is an induced subgraph, it is obtained by deleting vertices from $C_{2k}^+$. In order to obtain a 3-regular induced subgraph, if we delete vertex $i$ of the Hamilton cycle, then we also have to delete the vertex $i+5$: if we delete $i+j$, $1 \leq j < 5$, we obtain a vertex of degree two and for $j > 5$, we obtain a vertex of degree four. Therefore, if $2k$ is not a multiple of 5, the core $K$ cannot be 3-regular. Otherwise, we obtain a graph  $K'$ isomorphic to a cycle where every other edge is replaced by a diamond to obtain a 3-regular graph. However, the graph $K'$ is not vertex transitive, so $K \not\cong K'$. We conclude that $K$ is not 3-regular.

	    The only possibility is therefore, that $K$ is 4-regular, so $K \cong C_{2k}^+$ whenever $k$ is not a multiple of 3.
    \end{proof}
    From the two previous claims and the fact that odd cycles are cores, we conclude that if $G$ is from \Cref{itm:planar:dinter} of \Cref{thm:planar}, then  $G^\bullet$ is either $K_2$, an odd cycle or $DL_k$, where $k$ is not a multiple of 3, which concludes the proof.
\end{proof}

It might seem interesting, in particular as a comparison to general graph automorphisms, to consider shifts in graphs that admit crossing-free embedding on a more complicated surface than the plane. We remark that the central lemma that makes our structural description of planar graphs that admit shifts work is \Cref{lem:planar:samelength}, which says that all orbits of a shift automorphism have the same length. However, this does not hold for the graph shown in \Cref{fig:orbit:different}, which admits an embedding on the torus. This does not rule out the possibility that a nice description of toroidal graphs that admit shifts exists, but more elaborate techniques seem to be necessary.  Similarly, one could study $H$-minor free graphs where $H \in \{ K_{3,3}, K_5 \}$.

\section*{Generative AI disclosure} No generative AI tools were used to obtain the results in this paper. Furthermore, no generative AI tools were used to assist the writing process.

\bibliographystyle{plain}
\bibliography{bibliography}

\end{document}